\documentclass[reqno, 10pt]{amsart}

\usepackage{amsmath}
\usepackage{amssymb}
\usepackage{amsthm}
\usepackage{mathcomp}
\usepackage{moreenum}
\usepackage{textcomp}
\usepackage{mathtools}
\usepackage{faktor} 
\usepackage{thm-restate}
\usepackage{mathrsfs}

\usepackage{enumitem}

\usepackage{cases}

\usepackage{titletoc}

\usepackage{dsfont}

\usepackage{xcolor}

\usepackage{url}

 \usepackage[letterpaper,left=1in,right=1in,top=1.1in,bottom=1.1in]{geometry}

\usepackage[hidelinks,colorlinks=true, linkcolor=blue,citecolor=blue, urlcolor=blue]{hyperref}

\usepackage[super]{nth}

\usepackage{comment}

\usepackage{mathabx}

\usepackage{esint}

\usepackage{empheq}

\usepackage{cleveref}

\newcommand{\R}{\mathbb{R}}

\newcommand{\Z}{\mathbb{Z}}
\newcommand{\N}{\mathbb{N}}
\newcommand{\C}{\mathbb{C}}
\newcommand{\Sc}{\mathcal{S}}

\renewcommand{\H}{\mathbb{H}}
   
\newcommand{\T}{\mathbb{T}}

 \renewcommand{\Re}{\: \text{Re} \:}

\newcommand{\abs}[1]{\left| #1 \right|}

\newcommand{\pt}[1]{\left( #1 \right)}

\newcommand{\ra}{\rightarrow}

\makeatletter
\newcommand{\oset}[3][0.2ex]{%
  \mathrel{\mathop{#3}\limits^{
    \vbox to#1{\kern-2\ex@
    \hbox{$\scriptstyle#2$}\vss}}}}
\makeatother

\usepackage{scalerel,stackengine}
\stackMath
\newcommand\reallywidehat[1]{%
\savestack{\tmpbox}{\stretchto{%
   \scaleto{%
\scalerel*[\widthof{\ensuremath{#1}}]{\kern-.6pt\bigwedge\kern-.6pt}%
     {\rule[-\textheight/2]{1ex}{\textheight}}%WIDTH-LIMITED BIG WEDGE
   }{\textheight}%
}{0.5ex}}%
\stackon[1pt]{#1}{\tmpbox}%
}
\newcommand\reallywidecheck[1]{%
\savestack{\tmpbox}{\stretchto{%
   \scaleto{%
\scalerel*[\widthof{\ensuremath{#1}}]{\kern-.6pt\bigwedge\kern-.6pt}%
     {\rule[-\textheight/2]{1ex}{\textheight}}%WIDTH-LIMITED BIG WEDGE
   }{\textheight}%
}{0.5ex}}%
\stackon[1pt]{#1}{\scalebox{-1}{\tmpbox}}%
}
\newcommand\reallywidetilde[1]{%
\savestack{\tmpbox}{\stretchto{%
   \scaleto{%
\scalerel*[\widthof{\ensuremath{#1}}]{\kern-.6pt\sim\kern-.6pt}%
     {\rule[-\textheight/2]{1ex}{\textheight}}%WIDTH-LIMITED BIG WEDGE
   }{\textheight}%
}{0.5ex}}%
\stackon[1pt]{#1}{\tmpbox}%
}
\theoremstyle{definition}
\newtheorem{theorem}{Theorem}[section]
\newtheorem{proposition}[theorem]{Proposition}
\newtheorem{lemma}[theorem]{Lemma}
\newtheorem{corollary}[theorem]{Corollary}

\newtheorem{remark}[theorem]{Remark}

\newtheorem*{theorem*}{Theorem}
\newtheorem*{proposition*}{Proposition}
\newtheorem*{lemma*}{Lemma}

\newtheorem*{remark*}{Remark}
\newtheorem*{example*}{Example}
\newtheorem*{exercise*}{Exercise}
\newtheorem*{claim*}{Claim}

\newtheorem*{note*}{Note}
\newtheorem*{notation*}{Notation}
\newtheorem*{recall*}{Recall}
\newtheorem*{question*}{Question}
\newtheorem*{fact*}{Fact}
\makeatletter
\renewcommand{\section}{\@startsection{section}{1}%
  \z@% indent
  {2.0\baselineskip \@plus .3\baselineskip \@minus .2\baselineskip}% space before
  {1.0\baselineskip \@plus .2\baselineskip}% space after
  {\large\normalfont\centering\scshape}% <-- small caps
}
\makeatother

\title[Bilinear Strichartz estimates on $\H^d$]{Bilinear Strichartz estimates on the hyperbolic space}

\author[A. Kapetanios]{Antonios Kapetanios\textsuperscript{*}}
\thanks{\textsuperscript{*}This paper is part of the first author’s PhD thesis.}
\address{Mathematics Institute, Zeeman Building, University of Warwick, Coventry, CV4 7AL, United Kingdom}
\email{antonios.kapetanios@warwick.ac.uk}
\author[J. L. Rodrigo]{Jos\'{e} L. Rodrigo}
\address{Mathematics Institute, Zeeman Building, University of Warwick, Coventry, CV4 7AL, United Kingdom}
\email{j.rodrigo@warwick.ac.uk}
\author[V. Sohinger]{Vedran Sohinger}
\address{Mathematics Institute, Zeeman Building, University of Warwick, Coventry, CV4 7AL, United Kingdom}
\email{v.sohinger@warwick.ac.uk}

\date{}


\begin{document}  % Start of document ---------------------------------------

% Abstract
\begin{abstract}
We prove bilinear Strichartz estimates for general initial data on the hyperbolic space in dimensions $d\geq 2$. The proof is based on a product formula for hypergeometric functions by Halln\"as and Ruijsenaars \cite[Theorem 12]{HallnasRuijsenaars2018}. We also present an elementary proof of the same bilinear Strichartz estimates for radial initial data in dimensions $d\geq 3$, using the asymptotics of the Helgason spherical function \cite[Proposition 2.3]{GermainLeger2023}.
\end{abstract}

% Title
\maketitle

% Main text
\vspace{-1.2cm}

\section{Introduction} %-------------------------------------------------

\subsection{Statement of the problem and main results}
In this paper, we consider the linear Schr\"{o}dinger equation on the hyperbolic space $\H^d$:
\begin{equation} \label{linear_hyper_Schrodinger}
        i\partial_t u + \Delta_{\H^d}u = 0, \quad t \in \R,\quad x \in \H^d,
\end{equation}
with initial data 
\begin{equation*} \label{init_data}
    u(0,\cdot) = u_0 \in L^2(\H^d),
\end{equation*}
where $d\geq 2$ and $\Delta_{\H^d}$ denotes the nonpositive Laplace-Beltrami operator on $\H^d$.

We establish bilinear Strichartz estimates for solutions to \eqref{linear_hyper_Schrodinger}, which are localised at possibly different spectral frequencies, with general $L^2$ initial data, in dimensions $d\geq 2$. Additionally, we show that, in dimensions $2\leq d\leq4$, the estimates we obtain remain valid for arbitrarily small spectral frequencies. This result is dimensionally sharp (see Remark \ref{dim_countd5} and Proposition \ref{prop_bil_low_failure_dgeq5}).

 We also give an elementary proof of the bilinear Strichartz estimate for radial initial data, in dimensions $d\geq3$, based on pointwise bounds for the spherical function; see Section \ref{elem_sec}.
 
Our main result is as follows.

\begin{theorem} \label{thm_bil_d234}
Let $u,v: \R \times \H^d \ra \C$ be solutions to the linear Schr\"{o}dinger equation \eqref{linear_hyper_Schrodinger}, with initial data $u_0, v_0 \in L^2(\H^d)$, respectively. Assume that $u$ and $v$ are localised at spectral frequencies $N$ and $M$, respectively, with $N\geq M>0$. If $2\leq d\leq4$, then
\begin{equation} \label{Bil_hyp_estimate_d234}
    \|u v\|_{L^2(\R\times\H^d)} \lesssim_d \frac{M^{\frac{d-1}{2}}}{N^{\frac12}}\|u_0\|_{L^2(\H^d)}\|v_0\|_{L^2(\H^d)}.
\end{equation}
If $d\geq5$, the same estimate holds provided that $M\geq1$.
\end{theorem}

\begin{remark} \label{dim_countd5}
The dimensional restriction in \eqref{Bil_hyp_estimate_d234} when $N\geq M >0$ is necessary. More precisely, for any $d\geq5$, we construct solutions $u$ and $v_M$ to \eqref{linear_hyper_Schrodinger} with normalised radial initial data $f,g_M\in L^2(\H^d)$, such that
\[
    \|uv_M\|_{L^2(\R\times\H^d)} \gtrsim_d M^{\frac32}, \qquad \text{as } M\ra0^+.
\]
Thus, the estimate \eqref{Bil_hyp_estimate_d234} cannot hold uniformly for all $N\geq M>0$ when $d\geq5$.
\end{remark}

\subsection{Motivation for the problem and known results}

 In his seminal work, Strichartz \cite{Strichartz} established space-time estimates for solutions to linear dispersive equations. Since then, Strichartz estimates have been further developed and generalized in the Euclidean setting \cite{Bouclet_Tzvetkov_2008, ChoOzawaXia, Keel_Tao_1998, LeeLeeRoncal, Staffilani_Tataru_2002}, on compact Riemannian manifolds \cite{Burq_Gerard_Tzvetkov_2004} and on hyperbolic spaces \cite{Anker_Pierfelice_2009, Banica_2007}. They are especially useful in the study of local and global well-posedness  \cite{BourgainBook, Burq_Gerard_Tzvetkov_2004, CKSTT_2002_Almost, HerrKwak, TaoDispersive}, scattering and long-time behaviour \cite{Anker_Pierfelice_2009, Chen_2018} and almost-everywhere convergence \cite{Du_Guth_Li_2017, Du_Zhang_2019} of solutions to dispersive partial differential equations.

Bilinear Strichartz estimates for the Schr\"{o}dinger equation were first obtained by Bourgain \cite{Bourgain_1998_Refinements, Bourgain_1998_Scattering} to study the nonlinear Schr\"{o}dinger equation (NLS) in dimensions $d=2,3$. In particular, in dimension $d=2$, Bourgain \cite[Lemma 111]{Bourgain_1998_Refinements} obtained 
\begin{equation} \label{bil_Bourgain_R2}
    \| u v \|_{L^2(\R\times\R^2)} \lesssim \frac{M^\frac12}{N^\frac12} \|u_0\|_{L^2(\R^2)}\|v_0\|_{L^2(\R^2)},
\end{equation}
where $u, v$ are solutions to the linear Schr\"{o}dinger equation in $\R^2$, localised at frequencies $N,M$, $N\geq M$, with initial data $u_0, v_0 \in L^2(\R^2)$, respectively. The improvement that \eqref{bil_Bourgain_R2} offers compared to the linear Strichartz estimates occurs when $N\gg M$, that is, when the two solutions have widely separated frequencies.

Subsequent works established bilinear Strichartz estimates in various settings. In the Euclidean setting, Colliander et al.  \cite{Colliander_Keel_Staffilani_Takaoka_Tao_2008} established a variant of \eqref{bil_Bourgain_R2} in dimensions $d\geq 2$. For the fractional Schr\"{o}dinger equation, bilinear Strichartz estimates were established by Cho, Hwang, Kwon and Lee \cite{Cho_Hwang_Kwon_Lee_2015} in one dimension in both the periodic and nonperiodic settings, and by Wang \cite{Wang_2026_Rough} and the present authors \cite{Kapetanios_Rodrigo_Sohinger_2026} on $\R^d$ in dimensions $d\geq 2$. On compact Riemannian manifolds, Burq, G\'{e}rard and Tzvetkov \cite{Burq_Gerard_Tzvetkov_2004_Multilinear, Burq_Gerard_Tzvetkov_2005_Bilinear} established bilinear spectral projector estimates, while Hani \cite{Hani_2012_Bilinear} obtained bilinear Strichartz estimates on semiclassical time scales. Similar bilinear estimates were also proved for compact manifolds with boundary \cite{Jiang_2009_Bilinear} and irrational tori \cite{Fan_Staffilani_Wang_Wilson_2018}, while Song, Zhang and Zheng \cite{Song_Zhang_Zheng_2025} obtained bilinear Strichartz estimates on rescaled compact manifolds.

Bilinear Strichartz estimates are often used to establish global well-posedness of the NLS and other nonlinear dispersive equations below the energy regularity, when linear Strichartz estimates are insufficient. For instance, Colliander et al. \cite{CKSTT_2002_Almost, CKSTT_2008_Resonant} used the estimates obtained by Bourgain \cite{Bourgain_1998_Refinements, Bourgain_1998_Scattering} in combination with their $I$-method to establish global well-posedness for the defocusing cubic NLS in $H^s$ in dimensions $d=2,3$. The frequency gains obtained by bilinear estimates can be used to control high-low frequency interactions that arise in such almost-conservation arguments.

Bilinear Strichartz estimates are also useful in establishing bounds on the growth of Sobolev norms of solutions to nonlinear dispersive equations. Bourgain \cite{Bourgain_1996_Growth} and Staffilani \cite{Staffilani_1997_Growth} obtained polynomial-in-time bounds for higher Sobolev norms in several nonlinear dispersive problems. Later works of Colliander et al. \cite{CKSTT_2003_Polynomial, Colliander_Kwon_Oh_2012} for the NLS in the periodic and nonperiodic settings established similar bounds. Related polynomial bounds were established on $S^1$, on $\R$, and for the two-dimensional Hartree equation by the third author \cite{Sohinger_S1, VS_2011,  Sohinger_Hartree_2D}. For the fractional NLS, Wang \cite{Wang_2026_Rough} and the present authors \cite{Kapetanios_Rodrigo_Sohinger_2026} proved polynomial bounds using the bilinear Strichartz estimates for the fractional Schr\"{o}dinger equation.

During the preparation of this work, in a recent preprint, Gavrus \cite{Gavrus_2026} established the bilinear Strichartz estimate \eqref{Bil_hyp_estimate_d234} on $\H^d$ for $d\geq2$, for general $L^2$ initial data, using the same $TT^*$ argument in combination with the product formula for hypergeometric functions by Halln\"as and Ruijsenaars \cite[Theorem 12]{HallnasRuijsenaars2018}. Using the bilinear Strichartz estimate, he studied the defocusing cubic NLS on $\H^2$ with the $I$-method, and obtained global well-posedness in $H^s(\H^2)$ for $s>\frac47$. Our work also addresses the low-frequency regime $0<M<1$. In particular, we show that the same estimate holds for $N\geq M>0$ when $2\leq d\leq4$, whereas in dimensions $d\geq5$ such an extension fails in general.

\subsection{Methodology} \label{Methodology}
The proof of Theorem \ref{thm_bil_d234} is based on a $TT^*$ argument in combination with the product formula of Halln\"as and Ruijsenaars \cite[Theorem 12]{HallnasRuijsenaars2018} for hypergeometric functions. 

More specifically, we consider an operator $\mathcal T$ acting on tensor products of initial data for solutions to \eqref{linear_hyper_Schrodinger}. The corresponding $\mathcal T \mathcal T^*$ operator can then be expressed as a convolution operator with a radial-in-space kernel. This allows us to diagonalise the operator and reduce the problem to an $L^\infty$ bound for a scalar spectral multiplier that involves  a triple product of the spherical functions in $\H^d$. Using the product formula for hypergeometric functions of Halln\"as and Ruijsenaars \cite[Theorem 12]{HallnasRuijsenaars2018} and the hypergeometric representation of the spherical function \cite[page 957]{AnkerPierfelice_2014}, we obtain an explicit integral representation of this multiplier in terms of products of Gamma functions. We then establish the required bound using some elementary properties of the Gamma function.

We also provide an elementary proof of the bilinear Strichartz estimate for radial initial data in dimensions $d\geq3$ and for spectral frequencies $N\geq M\geq1$,  using the pointwise bounds for the spherical function in $\H^d$ \cite[Proposition 2.3]{GermainLeger2023}.  More precisely, using the spherical Fourier inversion formula, we write the product of solutions to \eqref{linear_hyper_Schrodinger} as an integral representation involving a product of spherical functions. The pointwise bounds for spherical function \cite[Proposition 2.3]{GermainLeger2023} then provide an appropriate bound for this product, which yields the desired bilinear estimate.

\subsection{Organisation of the paper}
In Section \ref{definitions_section}, we recall the theory of the Helgason Fourier transform. In Section \ref{main_result}, we prove the main result, i.e. Theorem \ref{thm_bil_d234}, via a $TT^*$ argument.  In Section \ref{just_TT_star}, we justify some of the estimates used in Section \ref{main_result} in the proof of Theorem \ref{thm_bil_d234}. In Section \ref{counter_dgeq5}, we provide a counterexample to the bilinear estimate when $N\geq M >0$ in dimensions $d\geq 5$. In Section \ref{elem_sec}, we present a proof of the same bilinear estimate for radial initial data in dimensions $d\geq 3$ using elementary methods, without invoking Halln\"as and Ruijsenaars' \cite[Theorem 12]{HallnasRuijsenaars2018} product formula for hypergeometric functions. Finally, in Section \ref{Appendix}, we collect some auxiliary estimates and identities, which we use in Section \ref{just_TT_star}.
 
\subsection{AI declaration}
AI (ChatGPT 5.X) was used for literature review in the early stages of the project. No mathematical ideas were discussed with AI. In addition to references the authors were familiar with, it found \cite{HallnasRuijsenaars2018}.

\subsection{Acknowledgements} The authors would like to thank Simon Myerson for introducing them to \cite{GermainLeger2023}.

\subsection{Licence}

For the purpose of open access, the authors have applied a Creative Commons Attribution (CC BY) licence to any Author Accepted Manuscript version arising from this submission.

\section{Fourier analysis on \texorpdfstring{$\H^d$}{Hᵈ}} \label{definitions_section}

In this section, we recall some well-known facts about the Helgason Fourier transform and the Littlewood-Paley operators on the hyperbolic space. 

Throughout this document, we denote by $\N$ the set $\{ 0, 1, 2, 3, 4, \ldots \}$. We also write $A\lesssim B$ if $A\leq C B$ for some $C>0$, and $A \ll B$ if $A\leq c B$ for some small $c>0$. If $A \lesssim B$ and $B \lesssim A$, we write $A \sim B$.  If $C$ depends on some parameter $p$, we write $C=C(p)$ or simply $A\lesssim_p B$.  Moreover, we denote the Japanese bracket of $x$ by
\[
\langle x \rangle := (1+|x|^2)^{\frac{1}{2}}.
\]

\subsection{The hyperbolic space \texorpdfstring{$\H^d$}{Hᵈ}}
 We use the hyperbolic model \cite{GermainLeger2023} for the hyperbolic space. For $x = (x_0,x_1,\ldots,x_d)$ and $y = (y_0,y_1,\ldots,y_d)$ in $\R^{d+1}$, we define the Minkowski bilinear form by
\begin{equation*} \label{mink_form_general}
    [x,y] := x_0 y_0 - x_1 y_1 - \cdots - x_d y_d.
\end{equation*}
The hyperbolic space is then defined by
\begin{equation*} \label{hyp_space_general}
    \H^d := \{x \in \R^{d+1} : [x,x] = 1,\ x_0 > 0\}.
\end{equation*}
\noindent
We define the origin of the hyperbolic space as
\[
    \mathbf 0 := (1,0,\ldots,0) \in \H^d.
\]
\noindent
 We consider the distance $d(x,y)$ given by
\begin{equation} \label{hyp_dist_mink_general}
    d(x,y) = \cosh^{-1}[x,y].
\end{equation}
Equivalently, $\H^d$ can be written in polar coordinates as
\begin{equation*}\label{hyp_polar_general}
    \H^d=\{(\cosh r,(\sinh r)\,\omega):r\in[0,\infty),\ \omega \in\mathbb S^{d-1}\},
\end{equation*}
where $r = d(x,\mathbf 0)$ and 
\[
\mathbb S^{d-1} := \{\omega \in \R^d : |\omega| = 1\},  \qquad  \omega_{d-1} := |\mathbb S^{d-1}|.
\]
In these coordinates, the standard Riemannian metric on $\H^d$ can be expressed as 
\begin{equation*} \label{hyp_metric_polar_general}
    g_{\H^d} = dr^2 + (\sinh r)^2 g_{\mathbb S^{d-1}},
\end{equation*}
where $g_{\mathbb S^{d-1}}$ denotes the standard round metric on $\mathbb S^{d-1}$. The corresponding volume measure is
\begin{equation} \label{hyp_volume_polar_general}
    dx = (\sinh r)^{d-1} \, dr \, d\omega = (\sinh r)^{2\rho} \, dr \, d\omega,
\end{equation}
where $d\omega$ denotes the standard surface measure on $\mathbb S^{d-1}$, and
\begin{equation} \label{rho_general}
    \rho := \frac{d-1}{2}, \qquad d \geq 2.
\end{equation}

For a function $f$ on $\H^d$, we denote its associated $L^2$-norm by its square as
\[
\|f\|_{L^2(\H^d)}^2 := \int_{\H^d} |f(x)|^2 dx =  \int_0^\infty \int_{\mathbb S^{d-1}} |f(r,\omega)|^2 (\sinh r)^{d-1}\,d\omega\,dr,
\]
where we used \eqref{hyp_volume_polar_general}. 

A function $f$ on $\H^d$ is called radial if it depends only on $r = d(x,\mathbf 0)$, and we will often write $f(r)$ instead of $f(x)$. We write $C_{c,\mathrm{rad}}^\infty(\H^d)$ for the space of radial functions in $C_c^\infty(\H^d)$, and $L_{\mathrm{rad}}^p(\H^d)$, $1\leq p \leq \infty$, for the space of radial functions in $L^p(\H^d)$.

For a radial function $f$ on $\H^d$, we denote its associated $L^2$-norm by its square as
\begin{equation} \label{radial_L2_norm_Hd}
    \|f\|_{L^2_{\mathrm{rad}}(\H^d)}^2 :=  \omega_{d-1} \int_0^\infty |f(r)|^2(\sinh r)^{d-1}\,dr.
\end{equation}

The Laplace-Beltrami operator on $\H^d$,  denoted by $\Delta_{\H^d}$, can be written as
\begin{equation} \label{def_hyp_laplacian}
\Delta_{\H^d} = \partial_r^2 + (d-1)\coth r\,\partial_r + \frac{1}{\sinh^2 r}\Delta_{\mathbb S^{d-1}}. 
\end{equation}
For radial functions, \eqref{def_hyp_laplacian} becomes
\begin{equation*} \label{def_hyp_laplacian_rad}
\Delta_{\H^d,\mathrm{rad}} = \partial_r^2 + (d-1)\coth r\,\partial_r.    
\end{equation*}

\subsection{The Helgason Fourier transform}

We define the Helgason Fourier transform using plane waves. For $\omega \in \mathbb S^{d-1}$, we set
\begin{equation*} \label{def_b_function}
    b(\omega) := (1,\omega),
\end{equation*}
and, for $\lambda \in \R$ and $\omega \in \mathbb S^{d-1}$, we define
\begin{equation} \label{plane_wave_general}
    h_{\lambda,\omega}(x) := [x,b(\omega)]^{i\lambda-\rho} = (x_0 - x_1 \omega_1 - \ldots - x_d \omega_d)^{i\lambda - \rho}, \qquad x \in \H^d.
\end{equation}
Since 
\begin{equation*} \label{b_omega_pos}
    [x,b(\omega)] > 0, \qquad \forall x \in \H^d,
\end{equation*} 
\eqref{plane_wave_general} is well-defined.

The plane waves $h_{\lambda,\omega}$ satisfy
\begin{equation*} \label{plane_wave_eigen_general}
    -\Delta_{\H^d} h_{\lambda,\omega} = (\lambda^2 + \rho^2) h_{\lambda,\omega}.
\end{equation*}
For $f \in C_c^\infty(\H^d)$, we define the Helgason Fourier transform by
\begin{equation} \label{helg_transform_general}
    \reallywidetilde f(\lambda,\omega) := [\mathcal F_x f](\lambda,\omega) := \int_{\H^d} f(x) h_{\lambda,\omega}(x) \, dx, \qquad \lambda > 0.
\end{equation}

\noindent
For $\lambda > 0$, we define the Harish-Chandra $\mathbf c$-function (see \cite[eq. (17)]{AnkerPierfelice_2014}) by 
\begin{equation} \label{c_func_general}
    \mathbf c(\lambda) := 2^\rho \pi^{\frac{d}{4}} \Gamma\left(\frac{d}{2}\right)^{\frac12} \frac{\Gamma(i\lambda)}{\Gamma(\rho + i\lambda)},
\end{equation}
where the Gamma function $\Gamma$ is defined in \eqref{def_Gamma_function}. We also define, for $\lambda > 0$, the Plancherel density by
\begin{equation} \label{planch_density_general}
   \mathfrak w_d(\lambda) := |\mathbf c(\lambda)|^{-2}.
\end{equation}
We extend $\mathfrak w_d$ continuously to $\lambda = 0$ by $\mathfrak w_d(0) := 0$.

\begin{proposition} \label{thm_helg_planch_general}
For every $f \in C_c^\infty(\H^d)$, one has the Helgason Fourier inversion formula
\begin{equation} \label{helg_inversion_general}
    f(x) = \frac{1}{\omega_{d-1}} \int_0^\infty \int_{\mathbb S^{d-1}} \reallywidetilde f(\lambda,\omega) \overline{h_{\lambda,\omega}(x)} \mathfrak w_d(\lambda) \, d\omega \, d\lambda,
\end{equation}
and the Plancherel identity
\begin{equation*} \label{helg_plancherel_general}
    \| f \|_{L^2(\H^d)}^2 = \frac{1}{\omega_{d-1}} \int_0^\infty \int_{\mathbb S^{d-1}} |\reallywidetilde f(\lambda,\omega)|^2 \mathfrak w_d(\lambda) \, d\omega \, d\lambda.
\end{equation*}
Moreover, the Helgason Fourier transform $\mathcal F_x$ extends uniquely to a unitary map
\[
    \mathcal F_x : L^2(\H^d) \longrightarrow   L^2\left((0,\infty) \times \mathbb S^{d-1};\frac{1}{\omega_{d-1}} \mathfrak w_d(\lambda) \, d\lambda \, d\omega\right),
\]
where, for $f \in L^2(\H^d)$, formula \eqref{helg_inversion_general} holds in the $L^2(\H^d)$ sense.
\end{proposition}
For the proof of Proposition \ref{thm_helg_planch_general}, see \cite[Section~3.3, equation~(3.3.5) and Theorem~3.3.2]{Bray_1994}. See also \cite[Section 2.1.2]{GermainLeger2023}, or \cite[Chapter IV]{Helgason_2000}.

For $\lambda \in \R$, we define the spherical function $ \Phi_\lambda: \H^d \ra \C$ by\footnote{This is well-defined for any $\lambda \in \R$, but we consider $\lambda>0$ in \eqref{sph_transform_kernel_general}.}
\begin{equation} \label{sph_func_general}
    \Phi_\lambda(x) := \frac{1}{\omega_{d-1}} \int_{\mathbb S^{d-1}} h_{\lambda,\omega}(x) \, d\omega.
\end{equation}
Some of the properties of the spherical function $\Phi_\lambda$ are stated below.

\begin{proposition} \label{prop_sph_basic_general}
The map $(\lambda,x) \mapsto \Phi_\lambda(x)$ is smooth on $\R \times \H^d$.  For every $\lambda \in \R$, the function $\Phi_\lambda$ is radial, and
\begin{align}
     \Phi_{-\lambda} = \Phi_\lambda &= \overline{\Phi_\lambda},   \notag  \\[4pt] %\label{cond_1}
      \Phi_\lambda(\mathbf 0) &= 1, \label{cond_2} \\[4pt]
     |\Phi_\lambda| &\lesssim 1. \label{cond_3}
\end{align}
Moreover,
\begin{equation} \label{sph_eigen_general}
    -\Delta_{\H^d} \Phi_\lambda = (\lambda^2 + \rho^2) \Phi_\lambda.
\end{equation}
If $f \in C_{c,\mathrm{rad}}^\infty(\H^d)$, then its Helgason transform \eqref{helg_transform_general} is independent of $\omega$ and is equal to its spherical transform \eqref{sph_transform_kernel_general}.
\end{proposition}
For the proof of Proposition \ref{prop_sph_basic_general}, see \cite[Section 2.2.1]{GermainLeger2023} and \cite[Chapter IV]{Helgason_2000}. We note that, since $\Phi_\lambda$ is radial by Proposition \ref{prop_sph_basic_general}, we may often write $\Phi_\lambda(r)$, where $r= d(\mathbf 0, x)$, instead of $\Phi_\lambda(x)$.

For $f \in C_{c,\mathrm{rad}}^\infty(\H^d)$, we define the spherical transform of $f$ by
\begin{equation} \label{sph_transform_kernel_general}
    \reallywidetilde f(\lambda) := \int_{\H^d} f(x) \Phi_\lambda(x) \, dx, \qquad\lambda >  0.
\end{equation}

\begin{proposition} \label{thm_sph_planch_general}
For every $f \in C_{c,\mathrm{rad}}^\infty(\H^d)$, one has the radial Helgason Fourier inversion formula
\begin{equation} \label{sph_inversion_kernel_general}
    f(r) =  \int_0^\infty \reallywidetilde f(\lambda) \Phi_\lambda(r) \mathfrak w_d(\lambda) \, d\lambda,
\end{equation}
and the radial Plancherel identity
\begin{equation} \label{sph_planch_general}
    \| f \|_{L^2_{\mathrm{rad}}(\H^d)}^2 =  \int_0^\infty |\reallywidetilde f(\lambda)|^2 \mathfrak w_d(\lambda) \, d\lambda.
\end{equation}
The spherical transform extends uniquely to a unitary map 
\[
   L_{\mathrm{rad}}^2(\H^d)  \longrightarrow  L^2\left((0,\infty); \,  \mathfrak w_d(\lambda) \, d\lambda\right),
\]
where, for $f \in L^2_{\mathrm{rad}}(\H^d)$, formula \eqref{sph_inversion_kernel_general} holds in the $L^2(\H^d)$ sense.
\end{proposition}
For the proof of Proposition \ref{thm_sph_planch_general}, see \cite[Theorem 3.3.1(i)--(ii)]{Bray_1994}; see also \cite[Chapter IV, Theorem 7.5]{Helgason_2000}.

For $f \in C_c^\infty(\H^d)$ and $h \in C_{c,\mathrm{rad}}^\infty(\H^d)$, we define the convolution
\begin{equation} \label{rad_conv_general}
    (f*h)(x) := \int_{\H^d} f(y) h\bigl(d(x,y)\bigr) \, dy,
\end{equation}
where $d(x,y)$ is defined in \eqref{hyp_dist_mink_general}.

\begin{proposition} \label{prop_rad_conv_general}
The convolution in \eqref{rad_conv_general} extends uniquely to $f \in L^2(\H^d)$ and $h \in L^1_{\mathrm{rad}}(\H^d)$, and
\begin{equation} \label{young_bound}
    \| f*h \|_{L^2(\H^d)} \leq  \| f \|_{L^2(\H^d)} \| h \|_{L^1(\H^d)}.    
\end{equation}
Moreover,
\begin{equation} \label{rad_conv_diag_general}
    \reallywidetilde{f*h}(\lambda,\omega) = \reallywidetilde f(\lambda,\omega) \reallywidetilde h(\lambda)
\end{equation}
for almost every $(\lambda,\omega) \in (0,\infty) \times \mathbb S^{d-1}$.
\end{proposition}

\begin{proof}
For $f \in C_c^\infty(\H^d)$ and $h \in C_{c,\mathrm{rad}}^\infty(\H^d)$, \eqref{rad_conv_diag_general} follows from \cite[Section 2.2.1]{GermainLeger2023}.  For $h \in L^1_{\mathrm{rad}}(\H^d)$, homogeneity gives
\[
    \sup_{x \in \H^d} \int_{\H^d} |h(d(x,y))| \, dy = \| h \|_{L^1(\H^d)} = \sup_{y \in \H^d} \int_{\H^d} |h(d(x,y))| \, dx.
\]
Schur's test therefore gives \eqref{young_bound}, and by density we obtain a unique extension. To extend \eqref{rad_conv_diag_general} to general $f \in L^2(\H^d)$ and $h\in L^1_{\mathrm{rad}}(\H^d)$, we use \eqref{cond_3}, \eqref{young_bound} and Proposition \ref{thm_helg_planch_general}, and argue by density.
\end{proof}

For $f,g \in \Sc(\R)$, we define the Fourier and inverse Fourier transforms in time by
\[
      (\mathcal F_t f )(\tau) : =  \int_\R   e^{-2\pi it\tau} f(t) \,   dt,    \qquad (  \mathcal F_t^{-1}g)(t) := \int_\R e^{2\pi it\tau} g(\tau) \, d\tau.
\]

\begin{proposition} \label{thm_time_helg_planch_general}
For  $H \in C_c^\infty(\R \times \H^d)$, one has the inversion formula
\begin{equation*} \label{time_helg_inversion_general}
    H(t,x)  =  \frac{1}{\omega_{d-1}} \int_\R \int_0^\infty \int_{\mathbb S^{d-1}}  e^{i2\pi t\tau} (\mathcal F_t\mathcal F_x H)(\tau,\lambda,\omega) \overline{h_{\lambda,\omega}(x)} \mathfrak w_d(\lambda)  \, d\omega \, d\lambda \, d\tau,
\end{equation*}
and the Plancherel identity
\begin{equation} \label{time_helg_planch_general}
    \| H \|_{L^2(\R \times \H^d)}^2 =   \frac{1}{\omega_{d-1}}   \int_\R \int_0^\infty \int_{\mathbb S^{d-1}} |(\mathcal F_t\mathcal F_x H)(\tau,\lambda,\omega)|^2  \mathfrak w_d(\lambda)\, d\omega \, d\lambda \, d\tau.
\end{equation}
Moreover, $\mathcal F_t\mathcal F_x$   extends uniquely to a unitary map 
\[
   L^2(\R \times \H^d)    \longrightarrow    L^2\left(        \R \times (0,\infty) \times\mathbb S^{d-1};  \frac{1}{\omega_{d-1}}   \mathfrak w_d(\lambda)  \, d\tau \, d\lambda \, d\omega \right).
\]
\end{proposition}

Proposition \ref{thm_time_helg_planch_general} follows by applying the one-dimensional Fourier Plancherel theorem in $t$, together with Proposition \ref{thm_helg_planch_general}, and then using density.

\subsection{The Littlewood-Paley and Schr\"{o}dinger evolution operators}

 We define the nonnegative self-adjoint operator
\begin{equation*} \label{D_general}
    D := \sqrt{-\Delta_{\H^d} - \rho^2},
\end{equation*}
where $\rho = \frac{d-1}{2}$. We pick a non-increasing function
$\varphi_0 \in C_c^\infty([0,\infty);[0,1])$
such that
\[
    \operatorname{supp}\varphi_0 \subset [0,2)
    \qquad \text{and} \qquad
    \varphi_0 = 1 \text{ on } \left[0,\frac{3}{2}\right],
\]
and define
\[
\chi(y):=\varphi_0(y)-\varphi_0(2y).
\]
In this way, $\chi$ is a fixed cutoff function such that
\begin{equation} \label{chi_real_general}
    \chi \in C_c^\infty\pt{\pt{\frac{1}{2},2};[0,1]}.
\end{equation}
 Moreover,
\begin{equation*}  \label{chi_sum_1}
 \sum_{k\in\Z}\chi(2^{-k} y)=1,
\qquad y>0,   
\end{equation*}
and
\begin{equation*} \label{chi_sum_phi0}
    \sum_{j=0}^{\infty} \chi(2^j y) = \varphi_0(y), \qquad y>0.
\end{equation*}

For $N > 0$, we define
\begin{equation} \label{PN_general}
    P_N := \chi\left(\frac{D}{N}\right)
\end{equation}
as a multiplier.

Finally, we define the linear Schr\"{o}dinger flow by
\begin{equation} \label{flow_general}
    U(t) := e^{it\Delta_{\H^d}} = e^{-it(D^2+\rho^2)}.
\end{equation}

By \cite[Section 2.1.2]{GermainLeger2023}, the operator $P_N$ is bounded and self-adjoint on $L^2(\H^d)$, and satisfies
\begin{equation} \label{PN_selfadj_general}
    (P_N)^* = P_N, \qquad P_N(P_N)^* = (P_N)^2 = \chi\left(\frac{D}{N}\right)^2.
\end{equation}
In general $(P_N)^2 \neq P_N$, so $P_N$ is not an orthogonal projection.  The operators $U(t)$ are unitary on $L^2(\H^d)$ and satisfy
\begin{equation} \label{flow_helg_general}
    \reallywidetilde{U(t)f}(\lambda,\omega) = e^{-it(\lambda^2+\rho^2)} \reallywidetilde f(\lambda,\omega).
\end{equation}
In addition, the operators $U(t)$ and $P_N$ commute.

\section{Proof of Theorem \ref{thm_bil_d234}} \label{main_result}  %-------------------------- 

Using the notation of Section  \ref{definitions_section}, estimate \eqref{Bil_hyp_estimate_d234} is equivalent to showing
\begin{equation}\label{Bil_hyp_estimate_diff}
    \|(P_NU(t)f)\,(P_M U(t)g)\|_{L^2_{t,x}(\R\times\H^d)}\lesssim_d\frac{M^{\frac{d-1}{2}}}{N^{\frac12}}\|f\|_{L^2(\H^d)}\|g\|_{L^2(\H^d)},
\end{equation}
for all $f, g \in L^2(\H^d)$. Thus, we wish to prove \eqref{Bil_hyp_estimate_diff} for $N\geq M>0$ when $2\leq d \leq 4$, and for $N\geq M\geq 1$ when $d\geq 5$.

As explained in Section \ref{Methodology},  we prove \eqref{Bil_hyp_estimate_diff} via a $TT^*$ argument. More specifically, we set 
\begin{equation}\label{tensor_trace_def}
    (\mathcal T_{N,M}F)(t,z):= \Bigl[ \Bigl( \bigl( U(t)P_N\bigr) \otimes \bigl(U(t)P_M\bigr) \Bigr)  F\Bigr] (z,z),
\end{equation}
initially defined on $C_c^\infty(\H^d\times\H^d)$, and $\mathcal T_{N,M}^*$ to be the formal adjoint of $\mathcal T_{N,M}$, initially defined on $C_c^\infty(\R\times\H^d)$. By the definition of $\mathcal T_{N,M}$ in \eqref{tensor_trace_def}, if $F=f\otimes g$, with $f,g \in C_c^\infty(\H^d)$, then
\begin{equation*}\label{tensor_trace_simple}
    \mathcal T_{N,M}(f\otimes g)= (P_NU(t)f)\,(P_MU(t)g),
\end{equation*}
and
\begin{equation*}\label{tensor_simple_norm}
    \|f\otimes g\|_{L^2(\H^d\times\H^d)}=\|f\|_{L^2(\H^d)}\|g\|_{L^2(\H^d)}.
\end{equation*}
Therefore, once we show that
\begin{equation*}  \label{tensor_trace_target}
    \|\mathcal T_{N,M}\|_{L^2(\H^d\times\H^d)\ra L^2(\R\times\H^d)}\lesssim_d \frac{M^{\frac{d-1}{2}}}{N^{\frac12}},
\end{equation*}
the claim follows.

We will in fact show that 
\begin{equation} \label{bTTstarbbMN}
\|\mathcal T_{N,M} \mathcal T_{N,M}^* h\|_{L^2(\R \times \H^d)} \lesssim_d \frac{M^{d-1}}{N}  \|h\|_{L^2(\R\times\H^d)}, \qquad     
\end{equation}
by proving that $\mathcal T_{N,M} \mathcal T_{N,M}^*$ is given by a multiplier $\mathfrak m = \mathfrak m_{N,M}$ that satisfies
\begin{equation} \label{m_bound_one}
\|\mathfrak m_{N,M}\|_{L^\infty} \lesssim_d \frac{M^{d-1}}{N},      \qquad  N \geq  16M,   \qquad M \geq1,
\end{equation}
for $d\geq 2$, and 
\begin{equation}  \label{m_bound_two}
\|\mathfrak m_{N,M}\|_{L^\infty} \lesssim_d \frac{M^3}{N},      \qquad  N\geq M > 0, \quad 0<M<1,
\end{equation}
when $2\leq d \leq 4$. In the remaining case, namely $M\leq N<16M$ with $M\geq1$, \eqref{bTTstarbbMN} follows from the linear Strichartz estimates.

We prove \eqref{m_bound_one} and \eqref{m_bound_two} in Section \ref{just_TT_star}. Assuming them, we prove the main theorem.

\begin{proof}[Proof of Theorem \ref{thm_bil_d234}]

We consider two cases:

\begin{enumerate} [label=(\alph*), wide=0pt, itemsep=0.8em, listparindent=\parindent]
    \item  $M\geq 1$. Suppose first that $N\geq16M$. Then, by \eqref{time_helg_planch_general}, \eqref{m_bound_one} and \eqref{TTstar_eq_1}, we    deduce that, for $d\geq 2$ and for all $N \geq 16 M$, $M\geq 1$,
\begin{align} 
\|\mathcal T_{N,M}^*h\|_{L^2(\H^d\times\H^d)}^2 &= \langle \mathcal T_{N,M} \mathcal T_{N,M}^*h,h\rangle_{L^2(\R\times\H^d)} \notag \\[6pt]
%----------
& \leq \| \mathcal T_{N,M} \mathcal T_{N,M}^*h\|_{L_{t,x}^2}  \|h\|_{L_{t,x}^2} \notag \\[6pt]
%-------
&\leq \|\mathfrak m_{N,M}\|_{L^\infty_{\tau,\nu}}\|h\|_{L^2_{t,x}}^2 \notag \\[4pt]
%----------
&\lesssim_d \frac{M^{d-1}}{N}\|h\|_{L^2(\R\times\H^d)}^2. \label{formal_adj_bd}
\end{align}

Thus, $\mathcal T_{N,M}^*$ extends by density to a bounded operator from $L^2(\R\times\H^d)$ to $L^2(\H^d\times\H^d)$, with norm bounded by $C_d \, M^{\frac{d-1}{2}}N^{-\frac12}$, for some $C_d>0$, and similarly for $\mathcal T_{N,M}$. Hence,
\[
\|\mathcal T_{N,M}\| = \|\mathcal T_{N,M}^*\|\lesssim_d
M^{\frac{d-1}{2}}N^{-\frac12},
\]
and therefore   
\begin{align*}
\|(P_NU(t)f) \,   (P_MU(t)g)\|_{L^2( \R \times \H^d)}
= \|\mathcal T_{N,M}(f\otimes g)\|_{L^2_{t,x}} & \lesssim_d M^{\frac{d-1}{2}}N^{-\frac12} \|f\otimes g\|_{L^2_{x,y}}  \\[4pt]
%--------
& \sim_d M^{\frac{d-1}{2}}N^{-\frac12}
\|f\|_{L^2(\H^d)} \|g\|_{L^2(\H^d)}.
\end{align*}
Suppose now that $   M\leq N<16M$.  By H\"{o}lder's inequality in spacetime, the Sobolev embedding  
\[
W^{\frac{d-2}{4},\frac{2d}{d-1}}(\H^d)\hookrightarrow L^4(\H^d)
\]
(see \cite[Section~2, p.~1858]{Anker_Pierfelice_2009}), and the Strichartz estimate with Schr\"{o}dinger pair $\bigl(4,\frac{2d}{d-1}\bigr)$  (see \cite[Theorem~3.6]{Anker_Pierfelice_2009}), we get
\begin{align*}
&\|(P_N  U (t)f)\,(P_M U (t)g)\|_{L^2_{t,x}(\R\times\H^d)} \notag\\[4pt]
%----------
&\quad\leq \|P_N U (t)f\|_{L^4_{t,x}(\R\times\H^d)}
\|P_M U (t)g\|_{L^4_{t,x}(\R\times\H^d)} \notag\\[4pt]
%----------
&\quad\lesssim_d N^{\frac{d-2}{4}}M^{\frac{d-2}{4}}
\|f\|_{L^2(\H^d)}\|g\|_{L^2(\H^d)}.
%\label{comp_freq_bil_Hd}
\end{align*}
Since $N \sim M$ and $M\geq 1$ in this region, the result follows.
%------------------------------------------------------
\item $0<M<1$. In this case, \eqref{m_bound_two} implies that
\[
     \|\mathfrak m_{N,M}\|_{L^\infty_{\tau,\nu}} \lesssim \frac{M^3}{N} \lesssim \frac{M^{d-1}}{N}
\]
for $2\leq d \leq 4$, and thus the result follows by repeating the same argument leading to \eqref{formal_adj_bd}.
\end{enumerate}

This completes the proof.
\end{proof}

\section{Justification of the \texorpdfstring{$TT^*$}{TT*} argument} \label{just_TT_star}

In this section, we justify the calculations of Section \ref{main_result}. More specifically, we show that $\mathcal T_{N,M} \mathcal T_{N,M}^*$ is given by a multiplier $\mathfrak m_{N,M}$, that is,
\[
(\mathcal F_t\mathcal F_x( \mathcal T_{N,M} \mathcal T_{N,M}^* h))(\tau,\nu,\omega) = \mathfrak m_{N,M}(\tau,\nu) (\mathcal F_t\mathcal F_xh)(\tau,\nu,\omega),
\]
where $\mathfrak m_{N,M}$ satisfies \eqref{m_bound_one} and \eqref{m_bound_two}.

We begin by deriving explicit formulas for $\mathcal T_{N,M}$ and its formal adjoint $\mathcal T_{N,M}^*$. 

\begin{lemma} \label{expr_T_and_adj_T}
  The operator $\mathcal T_{N,M}$ extends to a bounded operator from $L^2(\H^d \times \H^d)$ to $L^\infty(\R \times \H^d)$, and for every $F \in L^2(\H^d \times \H^d)$ it holds that
  \begin{equation}  \label{calT_F_formula}
   (\mathcal T_{N,M}F)(t,z) = \int_{\H^d}\int_{\H^d} \mathscr{K}_N(t;z,x) \mathscr{K}_M(t;z,y) F(x,y)\,dx\,dy,   
  \end{equation}
  where 
  \begin{equation}\label{tensor_kernel_spec}
  	\mathscr{K}_L(t;x,z) := \int_0^\infty e^{-it(\lambda^2+\rho^2)}\chi\left(\frac{\lambda}{L}\right)\Phi_\lambda\bigl(d(x,z)\bigr)\mathfrak w_d(\lambda)\,d\lambda
  \end{equation}
  is the kernel corresponding to the operator   
  \begin{equation}\label{tensor_kernel_action}
  	\bigl[ U (t)P_Lf\bigr](x)=\int_{\H^d}\mathscr{K}_L(t;x,z)f(z)\,dz.
  \end{equation}
  
  Similarly, the formal adjoint $\mathcal T_{N,M}^*$ extends to a bounded operator from $L^1(\R \times \H^d)$ to $L^2(\H^d \times \H^d)$, and for every $h \in L^1(\R \times \H^d)$ it holds that
  \begin{equation}\label{formal_adj_kernel}
  	\mathcal T_{N,M}^*h(x,y)   =   \int_\R\int_{\H^d}\overline{\mathscr{K}_N(t;z,x)\mathscr{K}_M(t;z,y)}h(t,z)\,dz\,dt.
  \end{equation}
\end{lemma}

\begin{proof}
	We prove \eqref{tensor_kernel_action} first for $f\in C_c^\infty(\H^d)$.  By \eqref{PN_general} and \eqref{flow_helg_general},
	\[
	\reallywidetilde{ U (t)P_Lf}(\lambda,\omega)=e^{-it(\lambda^2+\rho^2)}\chi\left(\frac{\lambda}{L}\right)\reallywidetilde f(\lambda,\omega).
	\]
	Applying the Helgason inversion formula \eqref{helg_inversion_general} and then substituting the definition \eqref{helg_transform_general} of $\reallywidetilde f$ gives
	\begin{align}
		\bigl[ U (t)P_Lf\bigr](x)
		=&\frac{1}{\omega_{d-1}}\int_0^\infty\int_{\mathbb S^{d-1}}e^{-it(\lambda^2+\rho^2)} \chi \left(\frac{\lambda}{L}\right)\reallywidetilde f(\lambda,\omega)\overline{h_{\lambda,\omega}(x)}\mathfrak w_d(\lambda) \, d\omega\, d\lambda \notag \\[4pt]
		%----------
		=  &   \frac{1}{\omega_{d-1}}\int_0^\infty\int_{\mathbb S^{d-1}}\int_{\H^d}e^{-it(\lambda^2+\rho^2)}\chi\left(\frac{\lambda}{L}\right) f(z)h_{\lambda,\omega}(z) \overline{h_{\lambda,\omega}(x)}\mathfrak w_d(\lambda)\, dz\,d\omega\,d\lambda. \label{int_U_PP}
	\end{align}
	
	Note that \eqref{int_U_PP} is absolutely convergent.  Indeed, the cutoff restricts $\lambda$ to the interval $[\frac L2,2L]$, the function $\mathfrak w_d$ is continuous on $[L/2,2L]$, $\omega\mapsto h_{\lambda,\omega}(x)$ is uniformly bounded for $\omega\in\mathbb S^{d-1}$ for any fixed $x \in \H^d$,  and $(z,\omega)\mapsto h_{\lambda,\omega}(z)$ is uniformly bounded for $z \in \operatorname{supp}(f)$, $\omega\in\mathbb S^{d-1}$, and $\lambda\in[L/2,2L]$.  Therefore, using Fubini's theorem and the spherical addition formula\footnote{See \cite[Proposition 3.1.3, p.~84]{Bray_1994} for the proof of identity \eqref{Formula_sph_add}.}
	\begin{equation}\label{Formula_sph_add}
		\frac{1}{\omega_{d-1}}\int_{\mathbb S^{d-1}}h_{\lambda,\omega}(z)\overline{h_{\lambda,\omega}(x)}\,d\omega=\Phi_\lambda\bigl(d(x,z)\bigr), \qquad \lambda\geq0, \enspace \enspace x,z\in\H^d,
	\end{equation}
	we obtain
	\begin{align*}
		\bigl( U(t)P_Lf\bigr)(x)
		=&\int_{\H^d}f(z)\left[\frac{1}{\omega_{d-1}}\int_0^\infty\int_{\mathbb S^{d-1}}e^{-it(\lambda^2+\rho^2)}\chi\left(\frac{\lambda}{L}\right)h_{\lambda,\omega}(z)\overline{h_{\lambda,\omega}(x)}\mathfrak w_d(\lambda) \,d\omega\,d\lambda\right]\,dz \\[4pt]
		%----------
		=&\int_{\H^d}f(z) \left[\int_0^\infty e^{-it(\lambda^2+\rho^2)}\chi\left(\frac{\lambda}{L}\right)\Phi_\lambda \bigl(d(x,z)\bigr)\mathfrak w_d(\lambda)\,d\lambda\right]\,dz \\[4pt]
		%----------
		=&\int_{\H^d}f(z) \mathscr{K}_L(t;x,z) \, dz,
	\end{align*}
	by \eqref{tensor_kernel_spec}. This proves \eqref{tensor_kernel_action} for $f\in C_c^\infty(\H^d)$. 
   
	Furthermore, by \eqref{tensor_kernel_spec}, the radial Plancherel identity \eqref{sph_planch_general} and the invariance of the Riemannian metric under isometries, we get
	\begin{equation}  \label{calcul_K_L2}
		\|\mathscr{K}_L(t;x,\cdot)\|_{L_z^2(\H^d)}^2 = \int_0^\infty\chi^2\left(\frac{\lambda}{L}\right)\mathfrak w_d(\lambda)\,d\lambda< \infty.    
	\end{equation}
	Therefore, the integral on the RHS of \eqref{tensor_kernel_action} is also well-defined for $f\in L^2(\H^d)$ by Cauchy-Schwarz, and \eqref{tensor_kernel_action} extends to $f\in L^2(\H^d)$  by density. 
    
	By \eqref{tensor_trace_def} and \eqref{tensor_kernel_action},
	\begin{align*}
	   (\mathcal T_{N,M}F)(t,z) &=  \int_{\H^d} \mathscr K_N(t;z,x) \left[ \int_{\H^d} \mathscr K_M(t;z,y)F(x,y)\,dy \right]dx \\[4pt]
       %-------------
      & = \int_{\H^d}\int_{\H^d} \mathscr{K}_N(t;z,x) \mathscr{K}_M(t;z,y) F(x,y)\,dx\,dy.
	\end{align*}
By the Cauchy-Schwarz inequality and \eqref{calcul_K_L2}, we have
\[
    \|\mathcal T_{N,M}F\|_{L^\infty(\R \times \H^d)} \lesssim_{d,N,M} \|F\|_{L^2(\H^d \times \H^d)}.
\]
Thus, by density, $\mathcal T_{N,M}$ extends uniquely to a bounded linear operator from $L^2(\H^d \times \H^d)$ to $L^\infty(\R \times \H^d)$. The same argument shows that the integral on the RHS of \eqref{calT_F_formula} is absolutely convergent for every $F \in L^2(\H^d \times \H^d)$, and hence \eqref{calT_F_formula} extends to all such $F$ by density.

The formula for $ \mathcal T_{N,M}^*$ follows similarly. 
\end{proof}

Lemma \ref{expr_T_and_adj_T} implies the following formula for $\mathcal T_{N,M} \mathcal T_{N,M}^*$.

\begin{lemma}
Let $h\in L^1(\R\times\H^d)$. The operator $\mathcal T_{N,M} \mathcal T_{N,M}^*$ can be written as
\begin{equation} \label{TTstar_oper}
	(\mathcal T_{N,M} \mathcal T_{N,M}^* h)(t,x) = \int_\R\int_{\H^d}K_N\bigl(t-s;d(x,z)\bigr)K_M\bigl(t-s;d(x,z)\bigr)h(s,z)\,dz\,ds,
\end{equation}
where
\begin{equation}\label{TTstar_kernel_spec}
	K_L(t;r) :=  \int_0^\infty e^{-it(\lambda^2+\rho^2)}\chi^2\left(\frac{\lambda}{L}\right)\Phi_\lambda(r)\mathfrak w_d(\lambda)\,d\lambda,
\end{equation}
and $K_L$ is the kernel corresponding to the operator 
\begin{equation}\label{TTstar_kernel_action}
	\bigl[ U (t)(P_L)^2f\bigr](x)=\int_{\H^d}K_L\bigl(t;d(x,z)\bigr)f(z)\,dz.
\end{equation}
Moreover, for almost every $(w,z) \in \H^d \times \H^d$, it holds that
\begin{equation} \label{calKcalK_K}
	\int_{\H^d} \overline{\mathscr{K}_L(t;z,\xi)} \mathscr{K}_L(s;w,\xi) \,d\xi = K_L\bigl(s-t;d(w,z)\bigr),
\end{equation}
where $\mathscr{K}_L$ is given in \eqref{tensor_kernel_spec}.

\end{lemma}

\begin{proof}
	We start by proving \eqref{TTstar_kernel_action}.  	 By \eqref{PN_general} and \eqref{flow_helg_general},
	\[  
	\reallywidetilde{ U (t)(P_L)^2f}(\lambda,\omega)=e^{-it(\lambda^2+\rho^2)}\chi^2\left(\frac{\lambda}{L}\right)\reallywidetilde f(\lambda,\omega).
	\]
	Therefore, the proof of \eqref{tensor_kernel_action} applies verbatim, with $\chi\left(\frac{\lambda}{L}\right)$ replaced by $\chi^2\left(\frac{\lambda}{L}\right)$, and gives \eqref{TTstar_kernel_spec} and \eqref{TTstar_kernel_action}, first for $f\in C_c^\infty(\H^d)$ and then for $f \in L^2(\H^d)$. Moreover,  \eqref{cond_3} and \eqref{sph_planch_general} give
	\begin{align} 
		\|K_L(t;\cdot)\|_{L_\mathrm{rad}^\infty(\H^d)}&\lesssim_d \int_0^\infty\chi^2\left(\frac{\lambda}{L}\right)\mathfrak w_d(\lambda)\,d\lambda<\infty, \label{K_L_Linfty}
	\end{align}
	and
	\begin{align}
		\|K_L(t;\cdot)\|_{L_\mathrm{rad}^2(\H^d)}^2& = \int_0^\infty   \chi^4\left(\frac{\lambda}{L}\right)  \mathfrak w_d(\lambda)\,d\lambda<\infty. \label{K_L_L2}
	\end{align}
	
	Hence the RHS of \eqref{TTstar_kernel_action} is well-defined for every $f\in C_c^\infty(\H^d)$, and the identity extends to $f\in L^2(\H^d)$ by density.
	%--------------------------------------

	By \eqref{PN_selfadj_general}, the unitarity of $ U (t)$, and the fact that $P_L$ commutes with $ U (t)$, we have\footnote{Here, $(U(t) P_L)^*$ denotes the adjoint of the operator $U(t) P_L : L^2(\H^d) \ra L^2(\H^d)$, where $t \in \R$ is fixed.}
	\begin{align*}
		(U(s) P_L) \, (U(t) P_L)^*
		&=  U (s) P_L P_L^*  U (-t) =  U (s-t) P_L^2.
	\end{align*}
	Hence, by \eqref{TTstar_kernel_action}, for every $f \in C_c^\infty(\H^d)$,
	\begin{equation} \label{AL_comp_kernel}
		\bigl[( U(s) P_L) (U(t) P_L)^* f\bigr](w) = \int_{\H^d} K_L\bigl(s-t;d(w,z)\bigr) f(z) \,dz
	\end{equation}
	for almost every $w \in \H^d$.

	On the other hand, 
	\begin{equation} \label{hghewwe11}
	\bigl[ (U(t) P_L)^* f\bigr](\xi) = \int_{\H^d} \overline{\mathscr{K}_L(t;z,\xi)} f(z) \,dz.    
	\end{equation}
	Consequently, using \eqref{tensor_kernel_action} and \eqref{hghewwe11}, we get
	\begin{align}
		\bigl[ (U(s) P_L) (U(t) P_L) ^* f\bigr](w)
		&= \int_{\H^d} \mathscr{K}_L(s;w,\xi) \left[\int_{\H^d} \overline{\mathscr{K}_L(t;z,\xi)} f(z) \,dz\right] d\xi  \notag \\[4pt]
		%----------
		&= \int_{\H^d} \left[\int_{\H^d} \overline{\mathscr{K}_L(t;z,\xi)} \mathscr{K}_L(s;w,\xi) \,d\xi\right] f(z) \,dz.  \label{eq_U_P}
	\end{align}
	
	Comparing \eqref{AL_comp_kernel} with \eqref{eq_U_P}, we see that the two locally integrable kernels
\begin{equation} \label{expr1}
    (w,z) \mapsto \int_{\H^d} \overline{\mathscr{K}_L(t;z,\xi)} \mathscr{K}_L(s;w,\xi) \,d\xi    
\end{equation}
and
\begin{equation} \label{expr2}
    (w,z) \mapsto K_L\bigl(s-t;d(w,z)\bigr)    
\end{equation}
define the same integral operator on $C_c^\infty(\H^d)$. By uniqueness of distributional kernels,  \eqref{expr1} and \eqref{expr2} agree almost everywhere on $\H^d \times \H^d$. This proves \eqref{calKcalK_K}. 

By \eqref{calT_F_formula}, \eqref{formal_adj_kernel}, Fubini's theorem and \eqref{calKcalK_K} with $L=N$ and $L=M$, we obtain, for almost every $(s,w) \in \R \times \H^d$,
\begin{align*}
     (\mathcal T_{N,M} \mathcal T_{N,M}^* h)(s,w) & = \int_{\H^d} \int_{\H^d} \mathscr{K}_N(s;w,x) \mathscr{K}_M(s;w,y) \left[\int_\R \int_{\H^d} \overline{\mathscr{K}_N(t;z,x) \mathscr{K}_M(t;z,y)} \, h(t,z) \,dz\,dt\right] \,dx\,dy \\[4pt]
    %----------
    & = \int_\R \int_{\H^d} h(t,z) \left[\int_{\H^d} \overline{\mathscr{K}_N(t;z,x)} \mathscr{K}_N(s;w,x) \,dx\right]  \left[\int_{\H^d} \overline{\mathscr{K}_M(t;z,y)} \mathscr{K}_M(s;w,y) \,dy\right] \,dz\,dt \\[4pt]
    %----------
    & = \int_\R \int_{\H^d} K_N\bigl(s-t;d(w,z)\bigr) K_M\bigl(s-t;d(w,z)\bigr) h(t,z) \,dz\,dt.
\end{align*}
This proves \eqref{TTstar_oper}, and thus the proof is completed.
%--------------------------------------
\end{proof}

Using the representation \eqref{TTstar_oper} of $\mathcal T_{N,M} \mathcal T_{N,M}^*$, and the fact that its kernel is radial, we can deduce that $\mathcal T_{N,M} \mathcal T_{N,M}^*$ is given by a multiplier $\mathfrak m_{N,M}$ with an explicit formula.

First, let us define
\begin{equation} \label{def_q_eq}
    q(\lambda,\mu) := \lambda^2 + \mu^2, \qquad \lambda,\mu>0.
\end{equation}
Moreover, we denote by $d\sigma_R(\lambda,\mu)$, or simply $d\sigma(\lambda,\mu)$, the surface measure on the level set $q(\lambda,\mu)=R^2$.

\begin{lemma} \label{item_Claim_TTstar__eq}
	For every $h\in C_c^\infty(\R\times\H^d)$ and for almost every $(\tau,\nu,\omega)$, it holds that
	\begin{equation} \label{TTstar_eq_1}
		(\mathcal F_t\mathcal F_x( \mathcal T_{N,M} \mathcal T_{N,M}^* h))(\tau,\nu,\omega) = \mathfrak m_{N,M}(\tau,\nu)
		(\mathcal F_t\mathcal F_xh)(\tau,\nu,\omega),
	\end{equation}
	where $\mathfrak m_{N,M}$ is given by
    \begin{equation}\label{TTstar_mult_Hd}
    \mathfrak m_{N,M}(\tau,\nu)  :=  2\pi   \int\limits_{\substack{\lambda,\mu>0\\ q(\lambda,\mu) =-2\pi \tau-2\rho^2}} \chi^2\left(\frac{\lambda}{N}\right) \chi^2\left(\frac{\mu}{M}\right) \mathfrak q_\rho(\lambda,\mu,\nu)\frac{d\sigma(\lambda,\mu)}  {\abs{ \nabla_{\lambda,\mu} q(\lambda,\mu)}},
\end{equation}
and $\mathfrak q_\rho$ is defined by
\begin{equation} \label{q_q_def}
 \mathfrak q_\rho(\lambda,\mu,\nu) :=  \reallywidetilde{\Phi_{\lambda}\Phi_{\mu}}(\nu) \mathfrak w_d(\lambda)\mathfrak w_d (\mu).   
\end{equation}
\end{lemma}

\begin{proof}
By \eqref{K_L_Linfty} and \eqref{K_L_L2},  
\begin{equation*} \label{A_L1_L2}
	 K_N(u;\cdot )K_M(u;\cdot ) \in L^1(\H^d)\cap L^2(\H^d),    
\end{equation*}
uniformly in $u \in \R$. Hence, \eqref{TTstar_oper} can be written as
\begin{equation}\label{TTstar_rad_conv}
	( \mathcal T_{N,M} \mathcal T_{N,M}^* h)(t,x)=\int_\R\bigl[h(s,\cdot)*K_N(t-s;\cdot)K_M(t-s;\cdot )\bigr](x)\,ds,
\end{equation}
and \eqref{rad_conv_diag_general} together with \eqref{TTstar_rad_conv} gives
\begin{equation}\label{TTstar_helg_conv}
	\reallywidetilde{( \mathcal T_{N,M} \mathcal T_{N,M}^* h)(t,\cdot)}(\nu,\omega)=\int_\R\reallywidetilde{h(s,\cdot)}(\nu,\omega)\reallywidetilde{K_N(t-s;\cdot)K_M(t-s; \cdot )}(\nu)\,ds.
\end{equation}

We next compute the spherical transform of $K_N(u;\cdot )K_M(u;\cdot )$.  Using \eqref{cond_3}, \eqref{sph_inversion_kernel_general}, \eqref{TTstar_kernel_spec}, \eqref{q_q_def}, the compact supports of the cutoff functions $\chi\left(\frac{\lambda}{N}\right)$ and $\chi\left(\frac{\mu}{M}\right)$, and Fubini's theorem, we deduce that
\begin{align}
	 K_N(u;r)K_M(u;r )
	& = \int_0^\infty\int_0^\infty e^{-iu(\lambda^2+\mu^2+2\rho^2)}\chi^2\left(\frac{\lambda}{N}\right)\chi^2\left(\frac{\mu}{M}\right)\Phi_\lambda(r)\Phi_\mu(r)\mathfrak w_d(\lambda)\mathfrak w_d(\mu)\,d\lambda\,d\mu \notag\\[4pt]
	%----------
	&=  \int_0^\infty              
    \left( \int_0^\infty\int_0^\infty e^{-iu(\lambda^2+\mu^2+2\rho^2)}\chi^2\left(\frac{\lambda}{N}\right)\chi^2\left(\frac{\mu}{M}\right)  \mathfrak q_\rho(\lambda,\mu,\nu)  \,d\lambda\,d\mu \right)  
    \Phi_\nu(r)\mathfrak w_d(\nu)\,d\nu.  \notag %\label{TTstar_prod_sph_exp}
\end{align}

Taking the Fourier transform in time of \eqref{TTstar_helg_conv} and using Fubini's theorem, we deduce that
\begin{align}
	(\mathcal F_t\mathcal F_x( \mathcal T_{N,M} \mathcal T_{N,M}^* h))(\tau,\nu,\omega)
	= & (\mathcal F_t\mathcal F_xh)(\tau,\nu,\omega) \pt{\int_\R e^{-i2\pi u\tau}
		\reallywidetilde{K_N(u;\cdot )K_M(u;\cdot )}(\nu)\,du}.
	\label{TTstar_time_factor}
\end{align}

It remains to identify the last factor in \eqref{TTstar_time_factor}. Using the identity
\[
\int_\R e^{-i2\pi u\alpha} \, du =  \delta(\alpha) \qquad \text{ in } \enspace \Sc'(\R_\tau),
\]
with $\alpha = \tau+ \frac{2\rho^2+\lambda^2+\mu^2}{2\pi}$, and the coarea formula, we deduce that the last factor in \eqref{TTstar_time_factor} is equal to
\[
2\pi \int\limits_{\substack{\lambda,\mu>0\\q(\lambda,\mu)=-2\pi \tau-2\rho^2}}    \chi^2\left(\frac{\lambda}{N}\right)\chi^2\left(\frac{\mu}{M}\right)\mathfrak q_\rho(\lambda,\mu,\nu)    \frac{d\sigma}   {|\nabla_{\lambda,\mu}q(\lambda,\mu)|} 
\]
 in $\Sc'(\R_\tau)$, where $q$ is defined in \eqref{def_q_eq}. This proves \eqref{TTstar_mult_Hd}, and thus the proof is completed.
\end{proof}

We now proceed to prove \eqref{m_bound_one} and \eqref{m_bound_two}. Roughly speaking, we achieve this in three steps:
\begin{enumerate}[label=\arabic*)]
    \item We obtain an explicit formula for $\mathfrak q_\rho$ in terms of Gamma functions,
    \item We then bound $\mathfrak q_\rho$ using the asymptotics of the Gamma function $\Gamma$, and finally
    \item We use the resulting estimates for $\mathfrak q_\rho$ to bound the multiplier $\mathfrak m$.
\end{enumerate}

We start with a useful representation of $\mathfrak q_\rho$ in terms of Gamma functions.

\begin{proposition} \label{def_lrho_V}
Let $d\geq2$ and let $\rho = \frac{d-1}{2}$. The function $\mathfrak q_\rho$ given in \eqref{q_q_def}  can be written as
\begin{equation} \label{mathfrak_q_rho_formula}
    \mathfrak q_\rho(\lambda,\mu,\nu)  = C_\rho' \; \frac{\displaystyle\left|\frac{1}{\Gamma(i\lambda)}\right|^2\left|\frac{1}{\Gamma(i\mu)}\right|^2\displaystyle\prod_{j=1}^4\left|\Gamma\left(\frac{\rho+is_j}{2}\right)\right|^2}{|\Gamma(\rho+i\nu)|^2},  \qquad \lambda,\mu,\nu\in[0,\infty),
\end{equation}
where 
\[
C_\rho' :=  \frac{\Gamma(2\rho)}{2^{2\rho+2}    \pi^{\rho+\frac32}  \Gamma(\rho)^2 \Gamma(\rho+\frac12)},
\]
and 
\begin{equation} \label{s1_s2_s3_s4}
s_1:=  \lambda+\mu+\nu, \qquad s_2 := \lambda+\mu-\nu, \qquad s_3 := \lambda-\mu+\nu, \qquad s_4 := \lambda - \mu - \nu.  
\end{equation}
\end{proposition}

\begin{proof}
First, let us define
\begin{equation} \label{def_I_rhoo_}
    \mathfrak l_\rho(\lambda,\mu,\nu) := \reallywidetilde{\Phi_\lambda \Phi_\mu}(\nu) \mathfrak w_d(\nu).
\end{equation}
By \eqref{q_q_def}, for $\lambda,\mu > 0$ and $\nu \geq 0$, we have
\[
    \mathfrak l_\rho(\lambda,\mu,\nu) = \mathfrak q_\rho(\lambda,\mu,\nu) \frac{\mathfrak w_d(\nu)}{\mathfrak w_d(\lambda) \mathfrak w_d(\mu)}.
\]
From this, using the radial Helgason Fourier inversion formula \eqref{sph_inversion_kernel_general} and the definition of $\mathfrak l_\rho$ in \eqref{def_I_rhoo_}, we obtain
\begin{equation} \label{I_fform}
\Phi_{\lambda}(r)\Phi_{\mu}(r) = \int_0^\infty  \mathfrak l_\rho(\lambda,\mu,\nu) \Phi_{\nu}(r)\,d\nu =  \int_0^{\infty}  \reallywidetilde{\Phi_{\lambda}\Phi_{\mu}}(\nu) \mathfrak w_d(\nu) \Phi_{\nu}(r)\,d\nu.   
\end{equation}

Moreover, by \cite[page 957]{AnkerPierfelice_2014}, the spherical function defined in \eqref{sph_func_general} can be written as
\begin{equation} \label{hypergeometric_sph_hyp}
    \Phi_\lambda(r)
    ={}_2F_1\left(\rho+i\lambda,\rho-i\lambda;
    \rho+\frac12;-\sinh^2\left(\frac r2\right)\right),
\end{equation}
where ${}_2F_1$ is the Gauss hypergeometric function.\footnote{We recall the definition of the Gauss hypergeometric function ${}_2F_1$: Let $a,b,c \in \C$ with $c \notin \{0,-1,-2,\ldots\}$. The Gauss hypergeometric function is defined for $|z|<1$ by
\[
    {}_2F_1(a,b;c;z) := \sum_{k=0}^{\infty} \frac{(a)_k (b)_k}{(c)_k} \frac{z^k}{k!},
\]
where $(q)_k$ denotes the Pochhammer symbol, defined by
\[
    (q)_0 := 1, \qquad (q)_k := q(q+1)\cdots(q+k-1), \qquad k \geq 1.
\]
If $q \notin \{0,-1,-2,\ldots\}$, then $(q)_k$ can  equivalently be written as
\[
    (q)_k = \frac{\Gamma(q+k)}{\Gamma(q)}.
\]
We use the same notation ${}_2F_1(a,b;c;z)$ for the analytic continuation of this function from the unit disk to $\C \setminus [1,\infty)$.} By \cite[Theorem 12]{HallnasRuijsenaars2018}, we have
\begin{align}
F(g;r,2p)F(g;r,2q) =\frac1{8\pi}\int_0^\infty F(g;r,2k)
\frac{ \displaystyle\prod_{\delta_1,\delta_2,\delta_3\in\{+1,-1\}} \Gamma\left(\frac{g+i\delta_1p+i\delta_2q+i\delta_3k}{2}\right)}
{\Gamma(g)^2 \displaystyle\prod_{\delta\in\{+1,-1\}} \Gamma(i\delta k)\Gamma(g+i\delta k)
}
\,dk,                                                    
\label{Hallnas_Ruijsenaars_prod_formula}
\end{align}
where $F:(0,\infty)\times\R\times\R \ra \C$ is defined by
\begin{equation*}
\label{Hallnas_Ruijsenaars_def_F}
    F(g;r,2k) : =\frac{\Gamma(g+ik)\Gamma(g-ik)}{2\Gamma(2g)}  {}_2F_1\left(g+ik,g-ik;g+\frac12;  -\sinh^2\left(\frac r2\right)\right).
\end{equation*}

 Using \eqref{hypergeometric_sph_hyp}, we have
\begin{equation} \label{F_and_sph_relation}
    F(\rho;r,2\lambda) = \frac{|\Gamma(\rho+i\lambda)|^2}{2\Gamma(2\rho)}    \Phi_\lambda(r) = A_\rho(\lambda) \Phi_\lambda(r),
\end{equation}
where 
\begin{equation*} \label{def_A_rho}
    A_\rho(\lambda) := \frac{|\Gamma(\rho+i\lambda)|^2}{2\Gamma(2\rho)}.
\end{equation*}

Taking $g =\rho = \frac{d-1}{2}$, $p=\lambda$, $q=\mu$ and renaming the integration variable $k$ as $\nu$ in \eqref{Hallnas_Ruijsenaars_prod_formula},  substituting \eqref{F_and_sph_relation} into
\eqref{Hallnas_Ruijsenaars_prod_formula}, and writing
\[\prod_{\delta_1,\delta_2,\delta_3=\pm1}\Gamma\left(\frac{\rho+i\delta_1\lambda+i\delta_2\mu+i\delta_3\nu}{2}\right)=\displaystyle\prod_{j=1}^4\left|\Gamma\left(\frac{\rho+is_j}{2}\right)\right|^2, 
\]
yields that \eqref{Hallnas_Ruijsenaars_prod_formula} can be written as
\[
A_\rho(\lambda)A_\rho(\mu) \Phi_\lambda(r)\Phi_\mu(r) =\frac1{8\pi}\int_0^\infty A_\rho(\nu)\Phi_\nu(r)\frac{\prod_{j=1}^4\left|\Gamma\left(\frac{\rho+is_j}{2}\right)\right|^2} {\Gamma(\rho)^2 |\Gamma(i\nu)|^2|\Gamma(\rho+i\nu)|^2} \,d\nu. \vspace{0.2cm}
\] 
 Dividing both sides by $A_\rho(\lambda)A_\rho(\mu)$ gives
\begin{equation} \label{eeee1122}
 \Phi_\lambda(r)\Phi_\mu(r)=\int_0^\infty C_\rho\frac{\left|\frac1{\Gamma(i\nu)}\right|^2 \prod_{j=1}^4 \left|\Gamma\left(\frac{\rho+is_j}{2}\right)\right|^2}{|\Gamma(\rho+i\lambda)|^2|\Gamma(\rho+i\mu)|^2} \Phi_\nu(r)\,d\nu.   
\end{equation}
Comparing \eqref{I_fform} with \eqref{eeee1122}, we deduce that the map $\mathfrak l_\rho$ defined in \eqref{def_I_rhoo_} can be written as
    \begin{equation} \label{mathfrak_l_rho_def}
    \mathfrak l_\rho(\lambda,\mu,\nu)
    = C_\rho   \frac{  \displaystyle \left|\frac{1}{\Gamma(i\nu)} \right|^2 \displaystyle\prod_{j=1}^4\left|\Gamma\left(\frac{\rho+is_j}{2}\right)\right|^2 }
    {  |\Gamma(\rho+i\lambda)|^2 |\Gamma(\rho+i\mu)|^2}, \qquad \lambda,\mu, \nu \in[0,\infty),
\end{equation}
where 
\begin{equation*} \label{def_C_rho}
C_\rho : = \frac{\Gamma(2\rho)}{4\pi\Gamma(\rho)^2}.
\end{equation*}
Therefore, the definition of $\mathfrak q_\rho$ in \eqref{q_q_def}, the formula \eqref{mathfrak_l_rho_def} for $\mathfrak l_\rho$ and \eqref{def_I_rhoo_} yield \eqref{mathfrak_q_rho_formula}. This completes the proof.
\end{proof}

Now that we have obtained expression \eqref{mathfrak_q_rho_formula} for $\mathfrak q_\rho$, we turn our attention back to $\mathfrak m$, as given by \eqref{TTstar_mult_Hd}. Notice that if $-2\pi\tau - 2\rho^2 \leq 0$, the level set in \eqref{TTstar_mult_Hd} is empty, and hence $\mathfrak m = 0$. Thus, we may assume that $- 2\pi    \tau - 2\rho^2 > 0$.

Denote $R^2 := -2\pi \tau - 2\rho^2$. We parameterise the level set $q = R^2$ by
\[
    \lambda = \lambda_R(\mu) := \sqrt{R^2 - \mu^2} \qquad \text{for } \enspace 0 < \mu < R.
\]

Notice that
\[
    \lambda_R'(\mu) = \frac{-\mu}{\lambda_R(\mu)},
\]
and so the surface measure satisfies

\[
    d\sigma(\lambda, \mu) = \sqrt{1 + \lambda_R'(\mu)^2} \, d\mu = \frac{R}{\lambda_R(\mu)} \, d\mu.
\]
Since
\[
    |\nabla_{\lambda,\mu} q| = 2\sqrt{q(\lambda, \mu)} = 2R,
\]
we have
\begin{equation} \label{Coarea_Param_Hdgeq2}
    \frac{d\sigma(\lambda, \mu)}{|\nabla_{\lambda,\mu}q(\lambda,\mu)|}=\frac{d\mu}{2\lambda_R(\mu)}.
\end{equation}
and so we can rewrite $\mathfrak m$ as
\[
\mathfrak m =  \pi  \int_0^R    \chi^2\left(\frac{\lambda_R(\mu)}{N}\right)\chi^2\left(\frac{\mu}{M}\right)\mathfrak q_\rho(\lambda_R(\mu),\mu,\nu)    \frac{d\mu}   {\lambda_R(\mu)}.
\]

We now consider the implications of the cutoffs. By the definition of $\chi$ in \eqref{chi_real_general}, we have
\[
    \frac{N}{2} < \lambda < 2N, \qquad \text{ and } \qquad \frac{M}{2} < \mu < 2M.
\]
Also, notice that
\begin{equation} \label{High_Low_Support_Hdgeq2}
    \frac{\mu}{\lambda} \leq \frac{2M}{\frac{N}{2}} = \frac{4M}{N} \leq 4, \qquad \text{since } \enspace M \leq N.
\end{equation}
Therefore, on the support of the cutoff functions, we always have $\mu \leq 4\lambda$. If, in addition, $M \leq 1$, then $\mu \leq 2$.

Finally, we focus on the function $\mathfrak q_\rho$, which is given in \eqref{q_q_def}. Using \eqref{Gamma_fixed_line_basic} and \eqref{Gamma_simple_upper_bounds_1}, we get
\[
    \frac{1}{|\Gamma(i\lambda)|^2} \lesssim \lambda e^{\pi\lambda},
\]
\[
    \frac{1}{|\Gamma(\rho + i\nu)|^2} \lesssim_d \langle \nu \rangle^{1 - 2\rho} e^{\pi|\nu|},
\]
\[
    \left|\Gamma\left(\frac{\rho}{2} + \frac{is_j}{2}\right)\right|^2 \lesssim_d \langle s_j \rangle^{\rho - 1} e^{-\frac{\pi}{2}|s_j|},
\]
and
\begin{equation} \label{bb11mu}
    \frac{1}{|\Gamma(i\mu)|^2} \lesssim \mu e^{\pi\mu}     
\end{equation}
or
\begin{equation}  \label{bb22mu}
    \frac{1}{|\Gamma(i\mu)|^2} \lesssim \mu^2 e^{\pi\mu}.    
\end{equation}
We will use \eqref{bb22mu} in the regime $\mu \leq 2$ as it is more favourable for small $\mu$, while \eqref{bb11mu} is better for large $\mu$. 

Combining these estimates, we get
\begin{equation} \label{frakq_first_bound}
    \mathfrak q_\rho(\lambda,\mu,\nu) \lesssim_d \lambda e^{\pi\lambda} \mu e^{\pi\mu} \langle \nu \rangle^{1 - 2\rho} e^{\pi|\nu|} \pt{ \prod_{j=1}^4 \langle s_j \rangle^{\rho - 1} } e^{-\frac{\pi}{2}\sum_{j=1}^4 |s_j|} ,  
\end{equation}
where we can replace $\mu$ by $\mu^2$ when appropriate.

The estimate \eqref{frakq_first_bound} suggests we should consider $\sum_{j=1}^4 |s_j|$. We have the following result.

\begin{lemma}  \label{sums1s2s3s4}
    Let $\lambda \geq \mu \geq 0,\nu\geq 0$ and set
    \[
     s_1 = \lambda + \mu + \nu, \quad s_2 = \lambda + \mu - \nu, \quad s_3 = \lambda - \mu + \nu, \quad s_4 = \lambda - \mu - \nu.
    \]
    Then, it holds that
\begin{equation}  \label{sumcalDD}
    \sum_{j=1}^4 |s_j| = 2(\lambda + \mu + \nu) + 2\mathcal D,    
\end{equation}
where
\begin{equation} \label{defffD1}
    \mathcal D := \operatorname{dist}(\nu, [\lambda - \mu, \lambda + \mu]).    
\end{equation}
If, on the other hand, $ \mu \geq \lambda \geq 0, \nu\geq 0$, the same identity holds, provided we define
\begin{equation} \label{defffD2}
    \mathcal D := \operatorname{dist}(\nu, [\mu - \lambda, \lambda + \mu]).    
\end{equation}
\end{lemma}
We present the proof of Lemma \ref{sums1s2s3s4} in Section \ref{Lemma_sums1s2s3s_4}.

By \eqref{frakq_first_bound} and the identity \eqref{sumcalDD}, we have obtained the following bounds for $\mathfrak q_\rho$.

\begin{lemma}
 Let $d \geq 2$, let $\rho = \frac{d-1}{2}$, let $\mathfrak q_\rho$ be as in \eqref{mathfrak_q_rho_formula} and let  $\mathcal D$ be as in \eqref{defffD1}-\eqref{defffD2}. Then, for $\frac{1}{2} \leq \mu \leq \frac{\lambda}{4}$ and $\nu \geq 0$, it holds
\begin{align} \label{high_density_gamma_prelim_Hd}
     \mathfrak q_\rho(\lambda,\mu,\nu) \lesssim_d \lambda  \mu \langle \nu \rangle^{1 - 2\rho} \pt{ \prod_{j=1}^4 \langle s_j \rangle^{\rho-1} } e^{-\pi\mathcal D},
\end{align}
while for $0\leq \mu \leq 2$ and $\lambda, \nu \geq 0$, we have
\begin{align} \label{high_density_gamma_prelim_2_Hd}
     \mathfrak q_\rho(\lambda,\mu,\nu) \lesssim_d \lambda\mu^2 \langle \nu \rangle^{1 - 2\rho} \pt{ \prod_{j=1}^4 \langle s_j \rangle^{\rho-1} } e^{-\pi\mathcal D}. 
\end{align}
\end{lemma}

We now turn our attention to $\langle s_j \rangle$. Since $\mu \leq \frac{\lambda}{4}$, we have
\[
    \frac{3}{4}(\lambda + \nu) \leq s_3 \leq s_1 \leq \frac{5}{4}(\lambda + \nu),
\]
which implies
\begin{equation} \label{s1_s3_bound}
\langle s_1 \rangle^{\rho -1} \langle s_3 \rangle^{\rho -1} \lesssim_d \langle \lambda + \nu \rangle^{2\rho -2}.
\end{equation}
Finally,  by \eqref{s1_s2_s3_s4} and \eqref{defffD1}, we have
\begin{equation} \label{eel1ro1}
    s_2 - s_4 = 2\mu \quad \text{ and } \quad \mathcal D = \max\{0, -s_2, s_4\}  ,  
\end{equation}
and hence
\[
    |s_2|, |s_4| \leq 2\mu + \mathcal D.
\]
We are going to consider the cases $M \geq 1$ and  $0<M < 1$ separately. We start with the case $M\geq 1$.

\begin{corollary} \label{lem_int_den_all_cases_1}
    Let $d\geq2$, let $\rho = \frac{d-1}{2}$, and let $\mathfrak q_\rho$ and $q$ be as in \eqref{mathfrak_q_rho_formula} and \eqref{def_q_eq}, respectively. If $N\geq M \geq 1$ and $N\geq16M$, then, uniformly for $R>0$ and $\nu\geq0$,
\begin{equation} \label{Integrated_Density_Hdgeq2}
    \mathfrak m = \pi \int_0^R \chi^2\left(\frac{\lambda_R(\mu)}{N}\right) \chi^2\left(\frac{\mu}{M}\right) \mathfrak q_\rho(\lambda_R(\mu),\mu,\nu) \frac{d\mu}{\lambda_R(\mu)}  \lesssim_d\frac{M^{d-1}}{N}.
\end{equation}
\end{corollary}

\begin{proof}
First, using \eqref{high_density_gamma_prelim_Hd}, we show a suitable bound for $\mathfrak q_\rho$, namely
\begin{equation} \label{high_density_all_Hd}
    \mathfrak q_\rho(\lambda, \mu, \nu) \lesssim_d \frac{\mu^{d-1} e^{-c_d \mathcal D}}{\langle s_2 \rangle^{\frac12} \langle s_4 \rangle^{\frac12}}.
\end{equation}
    To begin, since $M\geq 1$ and $\frac{M}{2}<\mu < 2M$, we have $\mu \geq \frac12$, thus
\[
    \langle s_2 \rangle \langle s_4 \rangle \lesssim (\mu + \mathcal D)^2 \lesssim \mu^2 \langle \mathcal D \rangle^2.
\]
Using $\rho - \frac12 \geq 0$, we obtain
\begin{equation} \label{s2_s4_bound}
    \langle s_2 \rangle^{\rho-1} \langle s_4 \rangle^{\rho-1} = \frac{(\langle s_2 \rangle \langle s_4 \rangle)^{\rho-\frac12}}{\langle s_2 \rangle^{\frac12} \langle s_4 \rangle^{\frac12}} \lesssim_d \frac{\mu^{2\rho-1} \langle \mathcal D \rangle^{2\rho-1}}{\langle s_2 \rangle^{\frac12} \langle s_4 \rangle^{\frac12}}.
\end{equation}
Combining \eqref{high_density_gamma_prelim_Hd}, \eqref{s1_s3_bound} and \eqref{s2_s4_bound}, we get
\begin{equation} \label{q_b_pre}
    \mathfrak q_\rho(\lambda, \mu, \nu) \lesssim_d\lambda \langle \nu \rangle^{1-2\rho} \langle \lambda + \nu \rangle^{2\rho-2}  \frac{\mu^{2\rho} \langle \mathcal D \rangle^{2\rho-1} e^{-\pi\mathcal D}}{\langle s_2 \rangle^{\frac12} \langle s_4 \rangle^{\frac12}}.    
\end{equation}

Now, by the definition of $\mathcal D$ in \eqref{defffD1}-\eqref{defffD2}, we have
\[
    |\lambda - \nu| \leq \mu + \mathcal D \leq \frac\lambda4 + \mathcal D,
\]
and hence $\lambda \leq \frac43 (\nu + \mathcal D)$. In particular,
\begin{equation} \label{eq_ineq_l_n}
    \frac{\langle \lambda + \nu \rangle}{\langle \nu \rangle} \lesssim 1 + \frac\lambda{\langle \nu \rangle} \lesssim 1 + \mathcal D \lesssim \langle \mathcal D \rangle.    
\end{equation}
As $2\rho - 1 = d-2 \geq 0$, by \eqref{eq_ineq_l_n} we get
\begin{equation} \label{high_density_large_factor_Hd}
    \lambda \langle \nu \rangle^{1-2\rho} \langle \lambda + \nu \rangle^{2\rho-2} = \frac\lambda{\langle \lambda + \nu \rangle} \left(\frac{\langle \lambda + \nu \rangle}{\langle \nu \rangle}\right)^{2\rho-1} \lesssim_d \langle \mathcal D \rangle^{2\rho-1}.
\end{equation}

Thus, by  \eqref{q_b_pre} and \eqref{high_density_large_factor_Hd}, we deduce that 
\begin{equation} \label{qrho_1_2_3}
     \mathfrak q_\rho(\lambda, \mu, \nu) \lesssim_d \frac{\mu^{2\rho} \langle \mathcal D \rangle^{4\rho-2} e^{-\pi\mathcal D}}{\langle s_2 \rangle^{\frac12} \langle s_4 \rangle^{\frac12}}, \qquad  \frac12 \leq   \mu \leq  \frac\lambda4, \quad \nu\geq0.
\end{equation}
Since $4\rho - 2 \geq 0$ we have $\langle \mathcal D \rangle^{4\rho-2} e^{-\pi\mathcal D} \lesssim_d e^{-c_d \mathcal D}$, for some $c_d>0$. Using this in \eqref{qrho_1_2_3} yields  \eqref{high_density_all_Hd}.

We now turn our attention to \eqref{Integrated_Density_Hdgeq2}, which we show using the bound \eqref{high_density_all_Hd} for $\mathfrak q_\rho$ and a change of variables. First, for $0<\mu < R$, set
\begin{equation*} \label{def_B_E}
    S_2(\mu):=\lambda_R(\mu)+\mu-\nu \qquad \text{and} \qquad S_4(\mu):=\lambda_R(\mu)-\mu-\nu.    
\end{equation*}
Note that
\begin{equation} \label{BE_Rel_Hdgeq2}
    S_2(\mu)  -  S_4(\mu) = 2\mu.
\end{equation}

 Moreover, on the support of the cutoff functions, by \eqref{High_Low_Support_Hdgeq2} and since $N\geq 16M$, we have
\begin{equation} \label{lambdaRrel}
\frac{\mu}{\lambda_R(\mu)} \leq\frac{4M}{N} \leq\frac{4M}{16M} = \frac1 4,    
\end{equation}
which implies $\lambda_R(\mu) \geq 4\mu$ and hence
\begin{equation} \label{Dist_BE_Hdgeq2}
    \mathcal D = \operatorname{dist}\left(\nu,[\lambda_R(\mu)-\mu,\lambda_R(\mu)+\mu]\right)=\max\{0,-S_2(\mu),S_4(\mu)\}.
\end{equation}

By \eqref{Coarea_Param_Hdgeq2}, \eqref{high_density_all_Hd} and \eqref{Dist_BE_Hdgeq2}, together with $\lambda_R(\mu) \sim  N$ and $\mu \sim  M$, the LHS of \eqref{Integrated_Density_Hdgeq2} is bounded by
\begin{equation} \label{Integrated_Density_Reduction_Hdgeq2}
    C_d\frac{M^{d-1}}{N}\int\limits_{\substack{0<\mu < R\\[4pt] \lambda_R(\mu) \sim  N,\ \mu \sim  M}}\frac{\exp\left(-c_d \max\{0,-S_2(\mu),S_4(\mu)\}\right)}{\langle S_2(\mu)\rangle^{\frac12}\langle S_4(\mu)\rangle^{\frac12}}\,d\mu,
\end{equation}
where $c_d>0$ is the constant from \eqref{high_density_all_Hd}, and $C_d>0$ depends only on $d$. It remains to show that the integral in \eqref{Integrated_Density_Reduction_Hdgeq2} is bounded uniformly in $R$, $\nu$, $N$, and $M$.

We consider four cases according to the signs and relations of $S_2$ and $S_4$:
\begin{enumerate}[label=(\arabic*), leftmargin=23pt]
    \item  First suppose that $S_2(\mu), -S_4(\mu)\geq0$ and $S_2(\mu)\leq -S_4(\mu)$. By \eqref{BE_Rel_Hdgeq2}, one has $-S_4(\mu)\geq\mu\gtrsim M$ and $0\leq S_2(\mu)\leq\mu\lesssim M$. Hence, using the change of variables $y=S_2(\mu)$ we get
\begin{equation}  \label{intcomp1}
      \int\limits_{\substack{\lambda_R(\mu) \sim  N,\ \mu \sim  M\\[4pt] 0\leq S_2(\mu)\leq - S_4(\mu)}}\frac{1}{\langle S_2(\mu)\rangle^{\frac12}\langle S_4(\mu)\rangle^{\frac12}} d \mu \;\lesssim M^{-\frac12}\int_0^{2M}\langle y\rangle^{-\frac12}\,dy\lesssim_d 1. 
\end{equation}

To justify \eqref{intcomp1} in more detail, let
\[
    \mathcal A := \left\{\mu \in (0,R):\lambda_R(\mu) \sim  N,\ \mu \sim  M,\ 0\leq S_2(\mu)\leq - S_4(\mu)\right\}.
\]
On $\mathcal A$, the exponential factor in \eqref{Integrated_Density_Reduction_Hdgeq2} equals $1$, since $S_2(\mu), -S_4(\mu)\geq0$.  Moreover, \eqref{BE_Rel_Hdgeq2} and $S_2(\mu)\leq - S_4(\mu)$ imply
\[
    2 S_2(\mu)\leq S_2(\mu) - S_4(\mu) = 2\mu \leq - 2 S_4(\mu),
\]
and hence  $0\leq S_2(\mu)\leq\mu \leq  -S_4(\mu)$.
Since $\frac{M}{2}<\mu<2M$, we have that  $- S_4(\mu)\geq\mu >\frac{M}{2}$ and $0\leq S_2(\mu)\leq\mu \leq 2M$ on $\mathcal A$. Since $M\geq1$, it follows that
\[
    \langle S_4(\mu)\rangle^{-\frac12}\lesssim M^{-\frac12}.
\]
Therefore,
\[
    \int_{\mathcal A}\frac{1}{\langle S_2(\mu)\rangle^{\frac12}\langle S_4(\mu)\rangle^{\frac12}} d\mu \; \lesssim M^{-\frac12}\int_{\mathcal A}\langle S_2(\mu)\rangle^{-\frac12}\,d\mu.
\]
Now, let  $J_R:=\left\{\mu \in (0,R):\lambda_R(\mu) \geq 4\mu\right\}$.
Since $\lambda_R(\mu) = \sqrt{R^2-\mu^2}$, it holds that $\lambda_R(\mu) \geq 4\mu$ if and only if $\mu \leq \frac{R}{\sqrt{17}}$, thus $J_R=\left(0,\frac{R}{\sqrt{17}}\right]$. Since $\lambda_R(\mu) \geq 4\mu$ by \eqref{lambdaRrel}, we have $\mathcal A\subseteq J_R$. Furthermore, since
  \begin{equation} \label{BE_Der_Hdgeq2}
    \frac{3}{4}\leq S_2'(\mu) = 1-\frac{\mu}{\lambda_R(\mu)}\leq1, \qquad 1\leq -S_4'(\mu) = 1+\frac{\mu}{\lambda_R(\mu)}\leq\frac{5}{4},
\end{equation}
 the map $S_2:\mathcal A \ra S_2(\mathcal A) $ is a strictly increasing $C^1$ function on $\mathcal A$, and hence a change of variables yields
\begin{align*}
\int_{\mathcal A}\langle S_2(\mu)\rangle^{-\frac12}\,d\mu
&=\int_{S_2(\mathcal A)}\frac{\langle y\rangle^{-\frac12}}{S_2'(S_2^{-1}(y))}\,dy \leq\frac{4}{3}\int_{S_2(\mathcal A)}\langle y\rangle^{-\frac12}\,dy.
\end{align*}
Since $0\leq S_2(\mu)\leq2M$ on $\mathcal A$, one has $S_2(\mathcal A)\subseteq[0,2M]$, and therefore
\[
    \int_{\mathcal A}\langle S_2(\mu)\rangle^{-\frac12}\,d\mu\lesssim\int_0^{2M}\langle y\rangle^{-\frac12}\,dy.
\]
Finally, recalling that $\langle y \rangle=(1+y^2)^{\frac12}$ and using $M\geq1$, we obtain
\begin{align*}
\int_0^{2M}\langle y\rangle^{-\frac12}\,dy
&\leq\int_0^1 1\,dy+\int_1^{2M}y^{-\frac12}\,dy \lesssim M^{\frac12}.
\end{align*}
Combining the above estimates yields
\[
    \int_{\mathcal A}\frac{1}{\langle S_2(\mu)\rangle^{\frac12}\langle S_4(\mu)\rangle^{\frac12}} d \mu \;\lesssim M^{-\frac12}M^{\frac12}\lesssim_d 1,
\]
as claimed. 

\item On the region where $S_2(\mu), - S_4(\mu)\geq 0$ and $- S_4(\mu)\leq S_2(\mu)$, one has $S_2(\mu)\geq\mu\gtrsim M$ and $0\leq - S_4(\mu)\leq\mu\lesssim M$. Arguing as in (1), the change of variables $y= - S_4(\mu)$ and \eqref{BE_Der_Hdgeq2} give
\[
    \int\limits_{\substack{\lambda_R(\mu) \sim  N,\ \mu \sim  M\\[4pt] 0\leq -S_4(\mu)\leq S_2(\mu)}}\frac{1}{\langle S_2(\mu)\rangle^{\frac12}\langle S_4(\mu)\rangle^{\frac12}} d \mu \;\lesssim M^{-\frac12}\int_0^{2M}\langle y\rangle^{-\frac12}\,dy\lesssim_d 1.
\]

\item Next suppose that $S_2(\mu)<0$. Then $ - S_4(\mu)>0$, and \eqref{BE_Rel_Hdgeq2} gives
\[
    - S_4(\mu) = 2\mu+|S_2(\mu)|\gtrsim M+|S_2(\mu)|.
\]
By \eqref{Dist_BE_Hdgeq2}, the exponential factor in \eqref{Integrated_Density_Reduction_Hdgeq2} equals $e^{-c_d|S_2(\mu)|}$ on this region. Using the change of variables $y=-S_2(\mu)$ and \eqref{BE_Der_Hdgeq2}, and since $\langle y\rangle \geq 1$ and $\langle M+y\rangle \geq 1$,  we obtain
\[
    \int\limits_{\substack{\lambda_R(\mu) \sim  N,\ \mu \sim  M\\[4pt] S_2(\mu)<0}}\frac{e^{-c_d|S_2(\mu)|}}{\langle S_2(\mu)\rangle^{\frac12}\langle S_4(\mu)\rangle^{\frac12}}\,d\mu\lesssim \int_0^\infty\frac{e^{-c_d y}}{\langle y\rangle^{\frac12}\langle M+y\rangle^{\frac12}}\,dy \lesssim \int_0^\infty e^{-c_d y}\,dy\lesssim_d 1.
\]
\item Finally, if $- S_4(\mu)<0$, then $S_2(\mu)>0$ and
\[
    S_2(\mu) = 2\mu+|S_4(\mu)|\gtrsim M+|S_4(\mu)|.
\]
Thus, as in case (3), the change of variables $y=S_4(\mu)$, together with \eqref{Dist_BE_Hdgeq2} and \eqref{BE_Der_Hdgeq2}, gives
\[
    \int\limits_{\substack{\lambda_R(\mu) \sim  N,\ \mu \sim  M\\ S_4(\mu)>0}}\frac{e^{-c_d|S_4(\mu)|}}{\langle S_2(\mu)\rangle^{\frac12}\langle S_4(\mu)\rangle^{\frac12}}\,d\mu\lesssim\int_0^\infty\frac{e^{-c_d y}}{\langle M+y\rangle^{\frac12}\langle y\rangle^{\frac12}}\,dy\lesssim_d 1.
\]
\end{enumerate}
The four regions cover the domain of integration by \eqref{BE_Rel_Hdgeq2}. The integral in \eqref{Integrated_Density_Reduction_Hdgeq2} is therefore uniformly bounded, and \eqref{Integrated_Density_Hdgeq2} follows.

  This completes the proof.
\end{proof}

Lastly, we consider the case $0<M<1$.

\begin{corollary} \label{lem_int_den_all_cases_2}
    Let $d\geq2$, let $\rho = \frac{d-1}{2}$, and let $\mathfrak q_\rho$ and $q$ be as in \eqref{mathfrak_q_rho_formula} and \eqref{def_q_eq}, respectively. If $N \geq M > 0$ and $ M < 1$, then, uniformly for $R > 0$ and $\nu \geq 0$,
\begin{equation} \label{low_integr_density_Hd}
    \mathfrak m = \pi \int_0^R \chi^2\left(\frac{\lambda_R(\mu)}{N}\right) \chi^2\left(\frac{\mu}{M}\right) \mathfrak q_\rho(\lambda_R(\mu),\mu,\nu) \frac{d\mu}{\lambda_R(\mu)}  \lesssim_d \frac{M^3}{N}.
\end{equation}
\end{corollary}

\begin{proof}
First, we prove that 
\begin{equation} \label{LMtwo2}
\mathfrak q_\rho(\lambda,\mu,\nu) \lesssim_d \mu^2, \qquad  \lambda, \nu \geq 0, \quad 0 \leq \mu \leq 2.    
\end{equation}
To begin, assume that $\lambda \geq 4\mu$. Then, the estimates \eqref{s1_s3_bound} and \eqref{high_density_large_factor_Hd} remain valid. Therefore, by
\eqref{high_density_gamma_prelim_2_Hd},
\[
    \mathfrak q_\rho(\lambda, \mu, \nu) \lesssim_d \mu^2 \langle \mathcal D \rangle^{2\rho-1} \langle s_2 \rangle^{\rho-1} \langle s_4 \rangle^{\rho-1} e^{-\pi\mathcal D}.
\]
Moreover, by \eqref{eel1ro1} and $\mu \leq 2$, we have $|s_2|, |s_4| \leq 4 + \mathcal D$, and thus
\[
    \langle s_2 \rangle \langle s_4 \rangle \lesssim \langle \mathcal D \rangle^2.
\]
Since $\rho - \frac12 \geq 0$ and $\langle s_2 \rangle, \langle s_4 \rangle \geq 1$,
\[
    \langle s_2 \rangle^{\rho-1} \langle s_4 \rangle^{\rho-1} \leq (\langle s_2 \rangle \langle s_4 \rangle)^{\rho-\frac12} \lesssim_d \langle \mathcal D \rangle^{2\rho-1}.
\]
Consequently,
\begin{equation} \label{geogeo1}
    \mathfrak q_\rho(\lambda, \mu, \nu) \lesssim_d \mu^2 \langle \mathcal D \rangle^{4\rho-2} e^{-\pi\mathcal D} \lesssim_d \mu^2,    
\end{equation}
where the last inequality follows from $\mathcal D \geq 0$ and $\sup_{x \geq 0} \langle x \rangle^{4\rho-2} e^{-\pi x} < \infty$. 

 Suppose now that $0 \leq \lambda \leq 4\mu$. Since $0 \leq \mu \leq 2$, we have $0 \leq \lambda \leq 8$ and $\lambda + \mu \leq 10$. Thus, for every $j=1,2,3,4$, we have $\bigl||s_j| - \nu\bigr| \leq \lambda + \mu \leq 10$, and hence 
\begin{equation*} \label{s_nu_rel}
    \langle s_j \rangle \sim_d \langle \nu \rangle, \qquad \text{uniformly when } \enspace 0 \leq \lambda \leq 4\mu, \quad 0 \leq \mu\leq2,\quad\nu\geq 0.
\end{equation*}
Therefore,  by  \eqref{high_density_gamma_prelim_2_Hd}, we have
\begin{equation} \label{geogeo2}
    \mathfrak q_\rho(\lambda,\mu,\nu)  \lesssim_d \mu^2 \langle \nu \rangle^{1 - 2\rho} \pt{ \prod_{j=1}^4 \langle s_j \rangle^{\rho-1} } e^{-\pi\mathcal D} \lesssim_d \mu^2 \langle \nu \rangle^{2\rho-3} e^{-\pi\nu} \lesssim_d \mu^2, 
\end{equation}
where we used that $\mathcal D \geq \nu -  (\lambda+\mu) \geq     \nu-10$, that  $2\rho - 3 = d - 4$ and that $\sup_{\nu \geq 0} \langle \nu \rangle^{d-4} e^{-\pi\nu} < \infty$.
Therefore, by combining \eqref{geogeo1} and \eqref{geogeo2}, we deduce  \eqref{LMtwo2}.

We now turn our attention to \eqref{low_integr_density_Hd}. Since $\mu\leq 2M<2$ on the support of the cutoff functions, \eqref{Coarea_Param_Hdgeq2} and \eqref{LMtwo2} imply that
\begin{align*}
    \mathfrak m & = \pi \int_0^R \chi^2\left(\frac{\lambda_R(\mu)}{N}\right) \chi^2\left(\frac{\mu}{M}\right) \mathfrak q_\rho(\lambda_R(\mu),\mu,\nu) \frac{d\mu}{\lambda_R(\mu)}  \\[4pt]
%----------
    &\lesssim_d \int_0^R \chi^2\left(\frac{\lambda_R(\mu)}N\right) \chi^2\left(\frac{\mu}M\right) \frac{\mu^2}{\lambda_R(\mu)}\,d\mu \\[7pt]
%----------
    &\lesssim_d \frac{1}{N}\int_{\frac{M}{2}}^{2M} \mu^2\,d\mu \lesssim_d \frac{M^3}{N},
\end{align*}
which proves \eqref{low_integr_density_Hd}. This completes the proof.

\end{proof}

\section{Counterexample in \texorpdfstring{$d\geq 5$}{d≥5}} \label{counter_dgeq5}
So far, we have established  estimate \eqref{Bil_hyp_estimate_d234}, uniformly for all $N\geq M>0$ in dimensions $2\leq d \leq 4$, and uniformly for all $N\geq M \geq 1$ in dimensions $d\geq 5$. In this section, we show that the estimate \eqref{Bil_hyp_estimate_d234} does not hold uniformly for $N\geq M >0$ when $d\geq 5$.

In contrast to the Euclidean case, where the analogue of \eqref{Bil_hyp_estimate_d234} holds uniformly for all $N\geq M>0$ in dimensions $d\geq2$ (see \cite[Theorem A.3.1]{DinhPhD}), on the hyperbolic space, the Plancherel density \eqref{planch_density_general} satisfies 
\[
\mathfrak w_d(\lambda)\sim_d\lambda^2, \qquad \text{ as } \; \lambda\ra0^+,
\]
independently of $d$, whereas the corresponding Euclidean density behaves like $\lambda^{d-1}$. Thus,  the Plancherel measure on $\H^d$ is of order $M^3$ at low frequencies, compared with $M^d$ on $\R^d$, whereas the bilinear estimate \eqref{Bil_hyp_estimate_d234} requires increasingly strong decay in $M$ as the dimension increases. This discrepancy leads to the failure of the estimate when $d\geq5$, as we show below.

For convenience, we define
\begin{equation} \label{def_psi_lambda}
    \Psi_\lambda(r) :  =    |\mathbf c(\lambda)|^{-1}     \Phi_\lambda(r).
\end{equation}
Then, by Proposition \ref{thm_sph_planch_general}, for every $f\in L^2_{\mathrm{rad}}(\H^d)$, there exists a unique $F \in L^2(0,\infty)$ such that
\begin{equation} \label{repres_H_psi}
    f(r)=\int_0^\infty F(\lambda)\Psi_\lambda(r)\,d\lambda,
\end{equation}
in $L^2$, with
\begin{equation} \label{norm_H_psi}
    \|F\|_{L^2(0,\infty)} = \|f\|_{L^2_{\mathrm{rad}}(\H^d)}.
\end{equation}
The function $F$ can be written explicitly as $F (\lambda)    =    |\mathbf c(\lambda)|^{-1}   \reallywidetilde f(\lambda)$.

We use the above notation in what follows.

\begin{proposition} \label{prop_bil_low_failure_dgeq5}
 Let $d \geq 5$. The estimate
\begin{equation} \label{bil_low_false_dgeq5_}
    \| P_N U(t) f \, P_M U(t) g \|_{L^2_{t,x}(\R \times \H^d)} \lesssim_d \frac{M^{\frac{d-1}{2}}}{N^{\frac12}} \|f\|_{L^2(\H^d)} \|g\|_{L^2(\H^d)}
\end{equation}
does not hold uniformly for all  $N \geq M > 0$ and  $f,g \in L^2(\H^d)$.
\end{proposition}

\begin{proof}
We assume that \eqref{bil_low_false_dgeq5_} holds uniformly for all  $N \geq M > 0$ and  $f,g \in L^2(\H^d)$ and we argue by contradiction. More specifically, we construct solutions $u$ and $v_M$ to \eqref{linear_hyper_Schrodinger}, with initial data $f$ and $g_M$, respectively, such that
\begin{equation} \label{bil_fa_32}
 \|uv_M\|_{L^2(\R\times\H^d)} \gtrsim_d M^{\frac32}    
\end{equation}
as $M \ra 0^+$. Then, using \eqref{bil_low_false_dgeq5_} and \eqref{bil_fa_32} with $N=1$, we  get that
\[
M^{\frac{d-4}{2}} \gtrsim_d 1
\]
as  $M \ra 0^+$, which cannot hold when $d\geq 5$.

To construct such functions $u$ and $v_M$, we first pick a nonnegative function $h \in C_c^\infty((1,\frac{3}{2}))$ such that $\|h\|_{L^2(0,\infty)} = 1$, and set
\[
    f(r) := \int_0^\infty h(\lambda) \Psi_\lambda(r)\,d\lambda, \qquad g_M(r) := \int_0^\infty M^{-\frac12} h\left(\frac{\mu}{M}\right) \Psi_\mu(r)\,d\mu,
\]
where $\Psi_\lambda$ is defined in \eqref{def_psi_lambda}. By the radial Plancherel identity \eqref{sph_planch_general} and the change of variables $\mu = Ms$, we have $\|f\|_{L^2(\H^d)} = \|g_M\|_{L^2(\H^d)} = 1$.

Set 
\[
u(t,r) := P_1 U(t)f(r) \qquad \text{and} \qquad v_M(t,r) := P_M U(t)g_M(r).
\]
By \eqref{PN_general} and \eqref{flow_general},
\[
    u(t,r) = \int_0^\infty \chi(\lambda) h(\lambda) e^{-it(\lambda^2+\rho^2)} \Psi_\lambda(r)\,d\lambda.
\]
Likewise, we have
\begin{equation} \label{wM_scaled_dgeq5}
    M^{-\frac32} v_M(t,r) = \int_0^\infty \chi(s) h(s) e^{-it(M^2s^2+\rho^2)} \frac{\Psi_{Ms}(r)}{M}\,ds.
\end{equation}

By \eqref{cond_2}, 
\[
u(0,0) =   \int_0^\infty \chi(\lambda) h(\lambda)    |\mathbf c (\lambda)|^{-1}  \, d\lambda > 0.
\]

  By \eqref{c_func_general} and  \eqref{Gamma_func_eq}, 
\[
    \lim_{\lambda \ra 0^+} \frac{|\mathbf c(\lambda)|^{-1}}{\lambda}   =   \frac{\Gamma(\rho)}{2^\rho \pi^{\frac{d}{4}} \Gamma  \left(  \frac{d}{2}  \right)^{\frac12}} > 0.
\]
 Since $(\lambda,r) \mapsto \Phi_\lambda(r)$ is smooth by Proposition \ref{prop_sph_basic_general}, it follows that
\begin{equation} \label{psi_zero_asymp_dgeq5}
     \frac{\Psi_\lambda(r)}{\lambda}   \longrightarrow   c_d \Phi_0(r) \quad   \text{as } \lambda \ra 0^+, \qquad c_d := \frac{\Gamma(\rho)}{2^\rho \pi^{\frac{d}{4}} \Gamma\left(\frac{d}{2}\right)^{\frac12}} > 0,
\end{equation}
locally uniformly for $r \geq 0$. Thus, since $h$ is compactly supported away from zero,  \eqref{wM_scaled_dgeq5} and \eqref{psi_zero_asymp_dgeq5} imply that
\begin{equation} \label{wM_limit_dgeq5}
    M^{-\frac32} v_M(t,r) \longrightarrow C_d e^{-it\rho^2}\Phi_0(r), \qquad C_d := c_d \int_0^\infty s\chi(s)h(s)\,ds > 0,
\end{equation}
locally uniformly in $(t,r) \in \R \times [0,\infty)$ as $M \ra 0^+$.

Since $u(0,0)>0$, $\Phi_0(\mathbf 0) = 1$ and $u, \Phi_0$ are continuous, there exist $T,R,b>0$ such that $|u(t,r)| \geq b$ and $\Phi_0(r) \geq \frac12$ whenever $|t| \leq T$ and $0 \leq r \leq R$. By \eqref{wM_limit_dgeq5}, for all sufficiently small $M>0$,
\[
    |v_M(t,r)| \gtrsim_d M^{\frac32}, \qquad |t| \leq T, \quad 0 \leq r \leq R.
\]
Therefore, using \eqref{radial_L2_norm_Hd},
\begin{align*}
    \|u v_M\|_{L^2_{t,x}(\R \times \H^d)}^2 &\gtrsim_d \int_{-T}^T \int_0^R |u(t,r) v_M(t,r)|^2 (\sinh r)^{d-1}\,dr\,dt \\[4pt]
    %----------
     &\gtrsim_{b,d,T,R}  M^3 \int_0^R (\sinh r)^{d-1}\,dr \\[4pt]
    %----------
    & \gtrsim_{b,d,T,R}  M^3.
\end{align*}
Taking square roots proves \eqref{bil_fa_32}, which gives us the desired contradiction. This completes the proof.
\end{proof}

\section{Elementary proof of bilinear Strichartz estimates in the radial case for \texorpdfstring{$d\geq 3$}{d≥3}} \label{elem_sec}

In this section, we provide an elementary proof of the bilinear Strichartz estimate for radial initial data in dimensions $d\geq 3$. More specifically, we prove the following result.

\begin{theorem} \label{thm_rad_dgeq3}
Let $d\geq 3 $, and let $N\geq M \geq 1$. Then, for all $f,g\in L^2_{\mathrm{rad}}(\H^d)$, it holds
\begin{equation} \label{radial_bil_dgeq3}
    \|(P_NU(t)f)\,(P_MU(t)g)\|_{L^2_{t,x}(\R\times\H^d)}\lesssim_d \frac{M^{\frac{d-1}{2}}}{N^{\frac{1}{2}}}\|f\|_{L^2(\H^d)}\|g\|_{L^2(\H^d)}.
\end{equation}
\end{theorem}

Recall that $\Psi_\lambda$ is defined in \eqref{def_psi_lambda} by 
\begin{equation*} 
   \Psi_\lambda(r) =   |\mathbf  c(\lambda)|^{-1}   \Phi_\lambda(r).
\end{equation*}

 The main idea of the proof of Theorem \ref{thm_rad_dgeq3} is as follows. By  \eqref{repres_H_psi} and \eqref{norm_H_psi}, for $f,g \in L^2_{\mathrm{rad}}(\H^d)$ there exist $F,G\in L^2(0,\infty)$ such that
\begin{equation}  \label{fffgggFFFGGG}
    f(r)=\int_0^\infty F(\lambda)\Psi_\lambda(r)\,d\lambda, \qquad g(r)=\int_0^\infty G(\mu)\Psi_\mu(r)\,d\mu,
\end{equation}
in $L^2$, with
\begin{equation} \label{norm_equal}
    \|F\|_{L^2(0,\infty)}=\|f\|_{L^2_{\mathrm{rad}}(\H^d)}, \qquad \|G\|_{L^2(0,\infty)}=\|g\|_{L^2_{\mathrm{rad}}(\H^d)}.
\end{equation}
Then,
\begin{align*}
P_NU(t)f(r) &=\int_0^\infty e^{-it(\lambda^2+\rho^2)}   \chi \pt{\frac{\lambda}{N}} F(\lambda)    \Psi_\lambda(r)\,d\lambda, \\[4pt]
%----------
P_MU(t)g(r) &=\int_0^\infty e^{-it(\mu^2+\rho^2)}   \chi \pt{\frac{\mu}{M}} G(\mu)   \Psi_\mu(r)\,d\mu,
\end{align*}
and therefore
 \begin{align} 
    \big( P_NU(t)f\big) (r) \, & \big( P_MU(t)g\big) (r) \notag \\[4pt]
    %------------
    & =  e^{-2it\rho^2}  \int_0^\infty\int_0^\infty e^{-it(\lambda^2+\mu^2)}  \chi \pt{\frac{\lambda}{N}}\chi \pt{\frac{\mu}{M}}  F(\lambda) G(\mu) \Psi_\lambda(r) \Psi_\mu(r) \,d\lambda d\mu. \label{PNPMfg}
\end{align}
Thus, once we obtain appropriate bounds for the product $\Psi_\lambda \Psi_\mu$, we can deduce \eqref{radial_bil_dgeq3} using Plancherel's theorem and the Cauchy-Schwarz inequality. 

More specifically, the estimate we obtain for $\Psi_\lambda \Psi_\mu$ reads as follows:
\begin{equation} \label{prod_sph_eq}
    \|\Psi_\lambda\Psi_\mu\|_{L^2_{\mathrm{rad}}(\H^d)} \lesssim_d \min\{\lambda,\mu\}^{\frac{d-2}{2}}, \qquad \lambda,\mu\geq\frac12, \qquad  d\geq3.
\end{equation}
We show \eqref{prod_sph_eq} at the end of this section. Assuming \eqref{prod_sph_eq}, we prove Theorem \ref{thm_rad_dgeq3}.

\begin{proof}[Proof of Theorem \ref{thm_rad_dgeq3}]
Let $f,g \in L^2_{\mathrm{rad}}(\H^d)$   and let $F, G \in L^2(0,\infty)$ be such that \eqref{fffgggFFFGGG} and \eqref{norm_equal} hold. For simplicity, we set
\begin{equation} \label{freq_cut}
    F_N(\lambda):=\chi \pt{\frac{\lambda}{N}} F(\lambda), \qquad G_M(\mu)    :=\chi \pt{\frac{\mu}{M}} G(\mu).
\end{equation}
With this notation, \eqref{PNPMfg} becomes
\begin{equation*} 
    P_NU(t)f(r)\,P_MU(t)g(r)=e^{-2it\rho^2}\int_0^\infty\int_0^\infty e^{-it(\lambda^2+\mu^2)}F_N(\lambda)G_M(\mu)\Psi_\lambda(r) \Psi_\mu(r)\,d\lambda d\mu.
\end{equation*}

By the coarea formula and a change of variables, we have
\begin{align*}
 \int_0^\infty \int_0^\infty e^{-i  tq(\lambda,\mu)}F_N(\lambda)G_M(\mu)\Psi_\lambda \Psi_\mu\,d\lambda d\mu & = 2\pi \int_{\R}\int\limits_{\substack{q(\lambda,\mu) = 2\pi \tau\\\lambda\sim N,\ \mu\sim M}}\frac{e^{-i  tq(\lambda,\mu)}
F_N(\lambda)G_M(\mu)\Psi_\lambda \Psi_\mu}{|\nabla q(\lambda,\mu)|}\,d\sigma(\lambda,\mu)\,d\tau \\[4pt]
%---------------------
&  =  2\pi \int_{\R} e^{-i2\pi t \tau} \pt{ \enspace\int\limits_{\substack{q(\lambda,\mu) = 2\pi  \tau\\ \lambda\sim N,\ \mu\sim M}}\frac{
F_N(\lambda)G_M(\mu)\Psi_\lambda \Psi_\mu}{|\nabla q(\lambda,\mu)|}\,d\sigma(\lambda,\mu)} d\tau,
\end{align*} 
where $q$ is defined in \eqref{def_q_eq}. Thus, by Plancherel's theorem in $t$,\footnote{Note that if $\tau \leq 0$, then the level set $q=2\pi \tau$ is empty, and hence the corresponding integral vanishes.}
\begin{align}
    &\left\| \int_0^\infty \int_0^\infty e^{-itq(\lambda,\mu)} F_N(\lambda)G_M(\mu) \Psi_\lambda \Psi_\mu\,d\lambda d\mu \right\|_{L_t^2(\R;L^2_{\mathrm{rad}}(\H^d))}^2
    \notag \displaybreak[2] \\[6pt]
    %-------------------
    &= 4\pi^2 \left\| \int_\R e^{-i 2\pi t\tau}
    \pt{ \enspace \int\limits_{\substack{q(\lambda,\mu)=2\pi \tau\\  \lambda\sim N,\ \mu\sim M}} \frac{F_N(\lambda)G_M(\mu)\Psi_\lambda\Psi_\mu} {|\nabla q(\lambda,\mu)|}\,d\sigma(\lambda,\mu)
    }d\tau \right\|_{L_t^2(\R;L^2_{\mathrm{rad}}(\H^d))}^2
    \notag \\[6pt]
    %-------------------
    & \sim \left\| \enspace \int\limits_{\substack{q(\lambda,\mu)=2\pi \tau\\ \lambda\sim N,\ \mu\sim M}}  \frac{F_N(\lambda)G_M(\mu)\Psi_\lambda\Psi_\mu} {|\nabla q(\lambda,\mu)|}\,d\sigma(\lambda,\mu) \right\|_{L_\tau^2(\R;L^2_{\mathrm{rad}}(\H^d))}^2
    \notag \\[6pt]
    %-------------------
    & \sim \int_\R \left\| \enspace \int\limits_{\substack{q(\lambda,\mu)=2\pi \tau\\ \lambda\sim N,\ \mu\sim M}} \frac{F_N(\lambda)G_M(\mu)\Psi_\lambda\Psi_\mu} {|\nabla q(\lambda,\mu)|}\,d\sigma(\lambda,\mu) \right\|_{L^2_{\mathrm{rad}}(\H^d)}^2d\tau.
    \label{Plan_c}
\end{align}

By Cauchy-Schwarz inequality, we get, for almost every $\tau$,
\begin{align}
\left \| \enspace \int\limits_{\substack{q(\lambda,\mu)=2\pi \tau \\ \lambda\sim N,\ \mu\sim M}}\frac{F_N(\lambda)G_M(\mu)\Psi_\lambda \Psi_\mu}{|\nabla q(\lambda,\mu)|}\,d\sigma(\lambda,\mu)\right \|_{L^2_{\mathrm{rad}}(\H^d)}^2 & \leq \pt{\enspace \int\limits_{\substack{q(\lambda,\mu)= 2\pi \tau \\ \lambda\sim N,\ \mu\sim M}}\frac{\|\Psi_\lambda \Psi_\mu\|_{L^2_{\mathrm{rad}}(\H^d)}^2}{|\nabla q(\lambda,\mu)|}\,d\sigma(\lambda,\mu) } \notag\\[4pt]
%----------
& \times \pt{\enspace \int\limits_{\substack{q(\lambda,\mu)= 2\pi \tau \\ \lambda\sim N,\ \mu\sim M}}\frac{|F_N(\lambda)|^2|G_M(\mu)|^2}{|\nabla q(\lambda,\mu)|}\,d\sigma(\lambda,\mu) }. \label{HC_s}
\end{align}
By  \eqref{prod_sph_eq}, we have
\begin{equation*} 
    \|\Psi_\lambda \Psi_\mu\|_{L^2_{\mathrm{rad}}(\H^d)}\lesssim_d M^{\frac{d-2}{2}},
\end{equation*}
and thus, by \eqref{Coarea_Param_Hdgeq2}, we get
\begin{equation} \label{HSB}
    \int\limits _{\substack{q(\lambda,\mu)=2\pi \tau \\ \lambda\sim N,\ \mu\sim M}}\frac{\|\Psi_\lambda \Psi_\mu\|_{L^2_{\mathrm{rad}}(\H^d)}^2}{|\nabla q(\lambda,\mu)|}\,d\sigma(\lambda,\mu)\lesssim_d  \frac{M^{d-1}}{N},
\end{equation}
uniformly in $\tau$. Combining \eqref{norm_equal}, \eqref{freq_cut}, \eqref{Plan_c}, \eqref{HC_s}, and \eqref{HSB}, and applying the coarea formula backwards, we obtain
\begin{align*}
\|(P_NU(t)f)\,(P_MU(t)g)\|_{L^2_{t,x}(\R\times\H^d)}^2 & = \left\| \int_0^\infty \int_0^\infty  e^{-itq(\lambda,\mu)}F_N(\lambda)G_M(\mu)\Psi_\lambda \Psi_\mu\,d\lambda d\mu \right\|_{L_t^2(\R; L^2_{\mathrm{rad}}(\H^d))}^2 \displaybreak[2] \\[4pt]
%--------------
&\lesssim_d  \frac{M^{d-1}}{N} \int_\R\int\limits_{\substack{q(\lambda,\mu)=2\pi \tau \\ \lambda\sim N,\ \mu\sim M}}\frac{|F_N(\lambda)|^2|G_M(\mu)|^2}{|\nabla q(\lambda,\mu)|}\,d\sigma(\lambda,\mu) d\tau \notag\\[4pt]
%----------
& \sim_d \frac{M^{d-1}}{N} \int_0^\infty\int_0^\infty |F_N(\lambda)|^2|G_M(\mu)|^2\,d\lambda d\mu \notag\\[4pt]
%----------
& \sim_d  \frac{M^{d-1}}{N}\|F_N\|_{L^2(0,\infty)}^2\|G_M\|_{L^2(0,\infty)}^2 \notag \\[4pt]
%------------
& \lesssim_d  \frac{M^{d-1}}{N} \|f\|_{L^2(\H^d)}^2 \|g\|_{L^2(\H^d)}^2. \notag
\end{align*}
Taking square roots gives the desired estimate \eqref{radial_bil_dgeq3}. This completes the proof.
\end{proof}

To complete the proof of Theorem \ref{thm_rad_dgeq3}, it remains to prove the product estimate \eqref{prod_sph_eq}. The estimate \eqref{prod_sph_eq} essentially follows from the asymptotic bounds for the spherical function $\Phi_\lambda$ \cite[Proposition 2.3]{GermainLeger2023}.

We begin with the following result.

\begin{lemma} \label{pointw_est_Phi} 
Let $d\geq 2$. For every $\lambda\geq \frac12$ and every $r>0$, one has
\begin{equation} \label{unorm_bound}
    |\Phi_\lambda(r)|\lesssim_d (1+\lambda r)^{-\rho}\pt{\frac{r}{\sinh r}}^\rho,
\end{equation}
where $\Phi_\lambda$ is defined in \eqref{sph_func_general}.
\end{lemma}

\begin{proof}
We consider two cases, namely (A) $\lambda >1$, and (B) $\frac{1}{2}\leq\lambda \leq 1$.
\begin{enumerate}[label=(\Alph*), leftmargin=23pt]
    \item  Let $\lambda>1$. This case follows by \cite[Proposition 2.3]{GermainLeger2023}. More specifically:

\begin{enumerate}  [label=(\roman*), wide=10pt, listparindent=\parindent]
    \item If $0<r<\frac{1}{\lambda}$, then $r<1$ and the RHS of \eqref{unorm_bound} is comparable to $1$. In the same region, 
    \[
    \sup_{\substack{\lambda >1 \\ 0<r<\frac{1}{\lambda}}}  |\Phi_\lambda(r)| \lesssim 1
    \]
    by \cite[Proposition 2.3, 1st bullet]{GermainLeger2023}.
    
    \item If $\frac{1}{\lambda} < r < 1 $, then since $\lambda r\geq 1$, the absolute values of both the main term $ \frac{2^\rho}{\sqrt{\pi}}\Gamma\left(\rho+\frac12\right) \frac{\cos\left(|\lambda|r-\frac{\rho\pi}{2}\right)} {\lambda^\rho(\sinh r)^\rho}$ and the error term $O\left( \frac{1} {\lambda^{\rho+1}(\sinh r)^\rho r} \right)$ \cite[Proposition 2.3, 2nd bullet]{GermainLeger2023} of $\Phi_\lambda$ are bounded by $ C_d \lambda^{-\rho}(\sinh r)^{-\rho}$ for some $C_d>0$, and thus
\[
    |\Phi_\lambda(r)|\lesssim_d   \lambda^{-\rho}(\sinh r)^{-\rho}.
\]
Moreover,  since $r>\frac{1}{\lambda}$,
\[
    \lambda^{-\rho}(\sinh r)^{-\rho}=(\lambda r)^{-\rho} \pt{\frac{r}{\sinh r}}^\rho\lesssim_d (1+\lambda r)^{-\rho}\pt{\frac{r}{\sinh r}}^\rho.
\]
\item   If $r>1$, then since $\lambda >1$, the absolute values of both the main term $\frac{2^\rho}{\sqrt{\pi}}\Gamma\left(\rho+\frac12\right) \frac{\cos\left(|\lambda|r-\frac{\rho\pi}{2}\right)} {\lambda^\rho(\sinh r)^\rho}$ and the error term $O\left( \frac{1}{\lambda^{\rho+1}(\sinh r)^\rho} \right)$ \cite[Proposition 2.3, 3rd bullet]{GermainLeger2023} of $\Phi_\lambda$ are bounded by $ C_d \lambda^{-\rho}(\sinh r)^{-\rho}$ for some $C_d >0$, and thus
\[
    |\Phi_\lambda(r)|\lesssim_d   \lambda^{-\rho}(\sinh r)^{-\rho}.
\]
Since $r>1\geq \frac{1}{\lambda}$, we have 
\[
\lambda^{-\rho}(\sinh r)^{-\rho} \lesssim_d (1+\lambda r)^{-\rho}\pt{\frac{r}{\sinh r}}^\rho,
\]
as in case (ii).
\end{enumerate}

Lastly, \eqref{unorm_bound} follows by continuity at $r=\frac 1 \lambda$ and $r=1$. This proves \eqref{unorm_bound} for $\lambda>1$.

 \item We now consider the case $\frac12\leq\lambda\leq1$. We consider two subcases, $0<r\leq1$ and $r\geq 1$.
 
 First, if $0<r\leq1$, then by \eqref{cond_3},
\[
|\Phi_\lambda(r)| \lesssim 1.
\]
Additionally,
\[
    (1+\lambda r)^{-\rho}\pt{\frac{r}{\sinh r}}^\rho\sim_d  1,
\]
so \eqref{unorm_bound} follows in the region $0<r\leq1$.

  Suppose now that $r\geq1$. In this range, we argue using Duhamel's formula and Gronwall's inequality. First, let
\begin{equation} \label{vlambdadef}
     v_\lambda(r):=(\sinh r)^\rho\Phi_\lambda(r).   
\end{equation}
By \eqref{def_hyp_laplacian}, equation \eqref{sph_eigen_general} becomes
\begin{equation} \label{sph_rad_ode}
    \Phi_\lambda''(r)+2\rho\coth r\,\Phi_\lambda'(r)+(\lambda^2+\rho^2)\Phi_\lambda(r)=0.
\end{equation}
Substituting $\Phi_\lambda=(\sinh r)^{-\rho}v_\lambda$ into \eqref{sph_rad_ode}, we obtain
\begin{equation*} \label{sph_conj_ode}
    v_\lambda''(r)+\lambda^2v_\lambda(r)=\frac{\rho(\rho-1)}{\sinh^2r}v_\lambda(r).
\end{equation*}
Duhamel's formula therefore gives
\begin{align*}
v_\lambda(r)={} & v_\lambda(1)\cos(\lambda(r-1))+\frac{v_\lambda'(1)}{\lambda}\sin(\lambda(r-1)) +\frac{\rho(\rho-1)}{\lambda}\int_1^r\sin(\lambda(r-s))\frac{v_\lambda(s)}{\sinh^2s}\,ds. 
\end{align*}
Taking absolute values, and using $|\sin x|,|\cos x|\leq1$ and $\lambda^{-1}\leq 2$, we obtain, for $r\geq1$,
\begin{equation} \label{sph_Duhamel}
|v_\lambda(r)|\leq |v_\lambda(1)|+\frac{|v_\lambda'(1)|}{\lambda} + 2|\rho(\rho-1)|\int_1^r\frac{|v_\lambda(s)|}{\sinh^2s}\,ds.    
\end{equation}

By Proposition \ref{prop_sph_basic_general}, the map $(\lambda,r) \mapsto v_\lambda(r)$ is smooth on $\R \times (0,\infty)$, thus in particular
\begin{equation} \label{sph_initial_bound}
    \sup_{\frac12\leq\lambda\leq1}\bigl(|v_\lambda(1)|+|v_\lambda'(1)|\bigr)<\infty.
\end{equation}
Therefore, by \eqref{sph_Duhamel} and \eqref{sph_initial_bound}, we deduce that
\[
    |v_\lambda(r)| \lesssim_d
    1+\int_1^r\frac{|v_\lambda(s)|}{\sinh^2s}\,ds.
\]
Since $(\sinh(\cdot))^{-2}\in L^1([1,\infty))$, Gronwall's inequality yields
\[
    |v_\lambda(r)|\lesssim_d  \exp\pt{ C_d \int_1^r\frac{ds}{\sinh^2s}} \lesssim_d 1. 
\]
Consequently, by \eqref{vlambdadef}, 
\[
    |\Phi_\lambda(r)|\lesssim_d (\sinh r)^{-\rho}.
\]

Since $\frac12\leq\lambda\leq1$ and $r\geq1$, the RHS of \eqref{unorm_bound} is
\[
    (1+\lambda r)^{-\rho}\pt{\frac{r}{\sinh r}}^\rho=\bigl(\frac{r}{1+\lambda r}\bigr)^\rho(\sinh r)^{-\rho}\sim_d (\sinh r)^{-\rho}.
\]
Thus, \eqref{unorm_bound} also follows in the region $r\geq1$.
\end{enumerate}
This completes the proof.
\end{proof}

By the definition of $\Psi_\lambda$ in \eqref{def_psi_lambda}, Lemma \ref{pointw_est_Phi} immediately implies the following estimate for $\Psi_\lambda$. 

\begin{corollary} \label{pointw_sph_cor}
Let $d\geq 2$. For every $\lambda\geq\frac12$ and every $r>0$, one has
\begin{equation} \label{pointw_spherical_bound}
    |\Psi_\lambda(r)|\lesssim_d \lambda^\rho(1+\lambda r)^{-\rho}\pt{\frac{r}{\sinh r}}^\rho.
\end{equation}
\end{corollary}

\begin{proof}
The explicit formula \eqref{c_func_general} for the Harish--Chandra $\mathbf c$-function  gives
\begin{equation} \label{c_function_bound}
    |\mathbf c(\lambda)|^{-1} \lesssim_d   \lambda^\rho \qquad \text{for every } \lambda  \geq \frac12.
\end{equation}
Indeed, for $\lambda \gg 1$ this follows from its high-frequency asymptotic \cite[Section 2.1.2]{GermainLeger2023}, whereas for $\frac12\leq\lambda\lesssim  1$, $\lambda \mapsto \mathbf c(\lambda)$ is continuous and nonzero, thus $|\mathbf c(\lambda)|^{-1}$ is also continuous in this region, and therefore bounded. Combining \eqref{def_psi_lambda}, \eqref{unorm_bound}, and \eqref{c_function_bound}, we deduce \eqref{pointw_spherical_bound}.
\end{proof}

Finally, using the estimate \eqref{pointw_spherical_bound}, we can deduce the bound \eqref{prod_sph_eq} for the product $\Psi_\lambda\Psi_\mu$.

\begin{proof} [Proof of \eqref{prod_sph_eq}]
By symmetry, we may assume $\frac12\leq\mu\leq\lambda$. From \eqref{radial_L2_norm_Hd} and \eqref{pointw_spherical_bound}, we obtain 
\begin{align} 
\|\Psi_\lambda\Psi_\mu\|_{L^2_{\mathrm{rad}}(\H^d)}^2 &\lesssim_d \lambda^{2\rho}\mu^{2\rho}\int_0^\infty (1+\lambda r)^{-2\rho}(1+\mu r)^{-2\rho}\pt{\frac{r}{\sinh r}}^{4\rho}(\sinh r)^{2\rho}\,dr \notag\\[4pt]
%----------
&=\lambda^{2\rho}\mu^{2\rho}\int_0^\infty (1+\lambda r)^{-2\rho}(1+\mu r)^{-2\rho}\frac{r^{4\rho}}{(\sinh r)^{2\rho}}\,dr. \label{first_step_sph}
\end{align}
Since $r\leq \sinh r$ for $r\geq 0$, we have
\begin{equation*}
    \frac{r^{4\rho}}{(\sinh r)^{2\rho}}=r^{2\rho}\pt{\frac{r}{\sinh r}}^{2\rho}\leq r^{2\rho}.
\end{equation*}
Thus \eqref{first_step_sph} gives
\begin{equation} \label{second_step_sph}
    \|\Psi_\lambda\Psi_\mu\|_{L^2_{\mathrm{rad}}(\H^d)}^2\lesssim_d \lambda^{2\rho}\mu^{2\rho}\int_0^\infty r^{2\rho}(1+\lambda r)^{-2\rho}(1+\mu r)^{-2\rho}\,dr.
\end{equation}

Set $x=\lambda r$ and $R=\frac{\mu}{\lambda}\leq 1$. Then the  RHS of \eqref{second_step_sph} becomes
\begin{equation*} \label{integral_r}
    (\lambda^{2\rho}\mu^{2\rho}) \lambda^{-2\rho-1}\int_0^\infty x^{2\rho}(1+x)^{-2\rho}(1+Rx)^{-2\rho}\,dx.
\end{equation*}

Since $x^{2\rho}(1+x)^{-2\rho}\leq 1$ for every $x\geq 0$, and since $2\rho=d-1>1$ for $d\geq 3$, we have\footnote{Note that the integral on the LHS of \eqref{resc} diverges when $d=2$.}
\begin{align} \label{resc}
    \int_0^\infty x^{2\rho}(1+x)^{-2\rho}     (1+Rx)^{-2\rho}\,dx
    &\leq \int_0^\infty (1+Rx)^{-2\rho}\,  dx  \notag \\[4pt]
    &= \frac{1}{(2\rho-1)R}
    \lesssim_d R^{-1}.
\end{align}
Substituting  \eqref{resc} into \eqref{second_step_sph} gives
\begin{align}
\|\Psi_\lambda\Psi_\mu\|_{L^2_{\mathrm{rad}}(\H^d)}^2 &\lesssim_d (\lambda^{2\rho}\mu^{2\rho}) \lambda^{-2\rho-1}R^{-1} =\mu^{2\rho}\lambda^{-1}\frac{\lambda}{\mu} =\mu^{2\rho-1}. \label{final_prod_sph}
\end{align}
By \eqref{rho_general}, $2\rho-1=d-2$, thus \eqref{final_prod_sph} implies \eqref{prod_sph_eq}. This completes the proof.
\end{proof}

\section{Appendix}  \label{Appendix}  %--------------------------------------------------------------------

\subsection{The Gamma function} \label{subsec_Gamma_facts}

In this section, we collect some basic facts about the Gamma function $\Gamma$. Recall that 
\begin{equation} \label{def_Gamma_function}
\Gamma(z):=\int_0^\infty t^{z-1}e^{-t}\,dt,
\qquad \Re z>0.
\end{equation}

\begin{proposition} \label{prop_Gamma_facts}
The following properties hold for the Gamma function $\Gamma$:
\begin{enumerate} [label=(\roman*)]
    \item The Gamma function $\Gamma$ is meromorphic on $\C$, has no zeros and has simple poles exactly at $\{ 0,-1,-2,\ldots \}$.  \vspace{0pt}
%----- 
    \item Its reciprocal $ \frac 1 \Gamma$ extends to an entire function on $\C$, with simple zeros exactly at $\{0,-1,-2,\ldots\}$, and satisfies
\begin{equation*} \label{Gamma_recip_zero}
    \frac{1}{\Gamma(z)} = z + O(z^2) \qquad \text{as } z \ra 0,
\end{equation*}
%-----
    \item It holds that
    \begin{align}
       \label{Gamma_func_eq}
    \Gamma(z+1) & = z \Gamma(z), \qquad \forall  z\in\C\setminus\{0,-1,-2,\ldots\}, \\[4pt]
    %-------------
    % \label{Gamma_conj} 
    \hspace{3.5cm} \Gamma(\overline z) & = \overline{\Gamma(z)}, \qquad \forall 
z\in\C\setminus\{0,-1,-2,\ldots\},  \notag \\[6pt]
    %-------------
%\label{Gamma_reflection}
    \Gamma(z) \Gamma(1-z) & = \frac{\pi}{\sin(\pi z)}, \qquad \forall z \in \C \setminus \Z, \notag \\[6pt]
    %-------------
     \label{Gamma_imag_axis_basic}
    |\Gamma(ix)|^{-2} & = \frac{x \sinh(\pi x)}{\pi}, \qquad \forall x \in \R \setminus \{0\}, 
    \end{align}
    and
    \begin{equation*}
    %\label{Gamma_half_line_basic}
    \left| \Gamma\left(\frac12 + ix\right) \right|^{-2} = \frac{\cosh(\pi x)}{\pi}, \qquad \forall x \in \R. 
    \end{equation*}
%-----
\item For every fixed $a > 0$,
\begin{equation} \label{Gamma_fixed_line_basic}
    |\Gamma(a + ix)|^2 \sim_a \langle x \rangle^{2a-1} e^{-\pi |x|}, \qquad x \in \R.
\end{equation}
Moreover,
\begin{equation} \label{Gamma_simple_upper_bounds_1}
    \left|\frac{1}{\Gamma(ix)}\right|^{2} \lesssim |x| e^{\pi |x|},  \qquad x \in \R,
\end{equation}
and
\begin{equation} \label{Gamma_simple_upper_bounds_2}
    \left| \Gamma\left(\frac12 + ix\right) \right|^{-2} \lesssim e^{\pi |x|}, \qquad x \in \R.
\end{equation}
\end{enumerate}  
\end{proposition}

\begin{proof}
For the proof of (i)-(iii), see \cite[Chapter 10]{Beals_Wong_2020}.

We show (iv). The Stieltjes formula (see   \cite[Theorem 10.5.2]{Beals_Wong_2020}) tells us that 
\begin{equation} \label{Stielj}
\Gamma(z) = \sqrt{2\pi}\, z^{z-\frac12}e^{-z} \left(1+O\left(\frac1z\right)\right), \qquad |z|\ra\infty,    
\end{equation}
uniformly in every sector
\[
|\arg z|\leq\pi-\delta,
\qquad \delta>0.
\]

We apply \eqref{Stielj} with $z = a + ix$, where $a > 0$. First, assume that $x>0$, and set $z=a+ix=re^{i\theta}$, where $\theta = \arg z =\arctan\left(\frac{x}{a}\right)$. Then, we get that
\[
\Gamma(a+ix) = \sqrt{2\pi}\, (a+ix)^{a+ix-\frac12} e^{-(a+ix)} \left(1+O_a\left(\frac1x\right)\right),
\]
thus
\[
|\Gamma(a+ix)|=\sqrt{2\pi}\,r^{a-\frac12}e^{-x\theta-a}\left(1+O_a\left(\frac1x\right)\right).
\]

Since $e^{-x\theta-a} \sim e^{-\pi \frac x2}$, we further get that 
\[
|\Gamma(a+ix)|\sim_a \, x^{a-\frac12}e^{-\pi \frac x2} 
\qquad x\ra+\infty .
\]
Squaring gives
\[
|\Gamma(a+ix)|^2\sim_a x^{2a-1}e^{-\pi x}
\qquad x\ra+\infty.
\]
Using $\Gamma(\overline z)=\overline{\Gamma(z)}$ also gives that
\begin{equation} \label{b_asym_Gamma}
|\Gamma(a+ix)|^2\sim_a |x|^{2a-1}e^{-\pi|x|} \qquad |x|\ra\infty .    
\end{equation}

In addition, 
\begin{equation} \label{Gam_bound_Ra}
\frac{|\Gamma(a+ix)|^2}{\langle x\rangle^{2a-1}e^{-\pi|x|}} \sim_{a,R} 1 \qquad \text{ for } x\in [-R,R],    
\end{equation}
for any $R>0$. To see this, first note that $x\mapsto \langle x\rangle^{2a-1}e^{-\pi|x|}$ is continuous and strictly positive on $[-R,R]$, thus $0<c_{a,R} \leq \langle x\rangle^{2a-1}e^{-\pi|x|} \leq C_{a,R} < \infty$ on $[-R,R]$. Moreover, since $a>0$, $\Gamma$ has no poles at $a+ix$. Thus, $x\mapsto |\Gamma(a+ix)|^2$ is continuous and strictly positive on $[-R,R]$, hence  \eqref{Gam_bound_Ra} follows.

From \eqref{b_asym_Gamma} and \eqref{Gam_bound_Ra}, we deduce \eqref{Gamma_fixed_line_basic}.

For $y\geq 0$, we have  $\sinh y = \frac{e^y-e^{-y}}2 \leq \frac12e^y$. Using in addition \eqref{Gamma_imag_axis_basic}, we deduce that
\[
|\Gamma(ix)|^{-2} \leq \frac{|x|}{2\pi}e^{\pi|x|},   
\]
which proves \eqref{Gamma_simple_upper_bounds_1}. Finally, letting $a=\frac{1}{2}$ in \eqref{Gamma_fixed_line_basic} gives \eqref{Gamma_simple_upper_bounds_2}.
\end{proof}

\subsection{Proof of Lemma \ref{sums1s2s3s4}}   \label{Lemma_sums1s2s3s_4}

In this section, we prove Lemma \ref{sums1s2s3s4}.

\begin{proof}[Proof of Lemma \ref{sums1s2s3s4}] First, note that exchanging $\lambda$ and $\mu$ leaves $s_1,s_2$ and $\mathcal D$ unchanged, while 
\[
s_3(\mu,\lambda,\nu) =-s_4(\lambda,\mu,\nu), \qquad
s_4(\mu,\lambda,\nu) =-s_3(\lambda,\mu,\nu).
\]
Thus,
\[
\sum_{j=1}^4|s_j(\lambda,\mu,\nu)| = \sum_{j=1}^4|s_j(\mu,\lambda,\nu)|.
\]
We can therefore assume without loss of generality that $\lambda \geq \mu$. Under this assumption, we consider three cases.
\begin{enumerate}
    \item  Assume that 
    \begin{equation}  \label{eee111}
        \nu \leq \lambda - \mu. 
    \end{equation}
In this case,
\[
   \mathcal D = \lambda - \mu - \nu \geq 0.
\]
Moreover,
\begin{align*}
    |s_1| &= \lambda + \mu + \nu \geq 0 \quad \text{ since } \lambda, \mu, \nu \geq 0, \\
    %----------
    |s_2| &= \lambda + \mu - \nu \quad \text{ by } \eqref{eee111}, \\
    %----------
    |s_3| &= \lambda - \mu + \nu \geq 0 \quad \text{ since } \lambda \geq \mu, \nu \geq 0, \text{ and } \\
    %----------
    |s_4| &= \lambda - \mu - \nu \geq 0, \quad \text{ by } \eqref{eee111}.
\end{align*}
Therefore,
\begin{align*}
   \sum_{j=1}^4 |s_j| &= (\lambda + \mu + \nu) + (\lambda + \mu - \nu) + (\lambda - \mu + \nu) + (\lambda - \mu - \nu) \\
    %----------
    &= 4\lambda = 2(\lambda + \mu + \nu) + 2(\lambda - \mu - \nu)  \\
    %----------
    &= 2(\lambda + \mu + \nu) + 2\mathcal D. \qquad
\end{align*}

\item Assume now that
\begin{equation*}
     \lambda - \mu \leq \nu \leq \lambda + \mu.
\end{equation*}

In this case, we have
\begin{align}
       \lambda - \mu - \nu \leq 0, \label{gbv1} \\
        \lambda + \mu - \nu \geq 0, \label{gbv2}
\end{align}
and thus we get
\begin{align*}
    |s_1| &= \lambda + \mu + \nu \geq 0, \quad \text{ since } \lambda, \mu, \nu \geq 0, \\
    %----------
    |s_2| &= \lambda + \mu - \nu \geq 0, \quad \text{ by } \eqref{gbv2}, \\
    %----------
    |s_3| &= \lambda - \mu + \nu \geq 0, \quad \text{ since } \lambda \geq \mu, \nu \geq 0, \text{ and } \\
    %----------
    |s_4| &= -\lambda + \mu + \nu \geq 0, \quad \text{ by } \eqref{gbv1}.
\end{align*}
Moreover, $\mathcal D = 0$, and thus we deduce that
\[
    \sum_{j=1}^4 |s_j| = 2\lambda + 2\mu + 2\nu = 2(\lambda + \mu + \nu) + 2\mathcal D.
\]

\item Finally, let us assume that 
\begin{equation} \label{4starr}
\nu \geq \lambda + \mu.  
\end{equation}
In this case,
\[
   \mathcal D = \nu - \lambda - \mu = -\lambda - \mu + \nu,
\]
and
\begin{align*}
    |s_1| &= \lambda + \mu + \nu \quad \text{ since } \lambda, \mu, \nu \geq 0, \\
    %----------
    |s_2| &= -\lambda - \mu + \nu \quad \text{ by } \eqref{4starr}, \\
    %----------
    |s_3| &= \lambda - \mu + \nu \geq 0 \quad \text{ since } \lambda \geq \mu, \nu \geq 0, \text{ and } \\
    %----------
    |s_4| &= -\lambda + \mu + \nu \geq 0 \quad \text{ by } \eqref{4starr}.
\end{align*}
Thus,
\begin{align*}
 \sum_{j=1}^4 |s_j| &= 4\nu = 2(\lambda + \mu + \nu) + 2(-\lambda - \mu + \nu) = 2(\lambda + \mu + \nu) + 2\mathcal D.
\end{align*}
\end{enumerate}
This completes the proof.
\end{proof}

% Bibliography

\end{document}